\documentclass[11pt]{article}
\usepackage[a4paper,left=26mm,right=26mm,top=25mm,bottom=25mm,headheight=14pt]{geometry}
\usepackage[T1]{fontenc}
\usepackage{lmodern,microtype}
\usepackage{amsmath,amssymb,amsthm,mathtools,mathrsfs,bm}
\usepackage{booktabs,tabularx,array,enumitem}
\usepackage{xcolor,caption,placeins,etoolbox}
\usepackage{needspace}
\definecolor{linkblue}{rgb}{0.08,0.18,0.48}
\definecolor{softgray}{gray}{0.945}
\definecolor{midgray}{gray}{0.62}
\definecolor{accent}{rgb}{0.70,0.22,0.12}
\usepackage[colorlinks=true,linkcolor=linkblue,citecolor=linkblue,urlcolor=linkblue]{hyperref}
\usepackage{fancyhdr}
\renewcommand{\subsectionmark}[1]{}
\fancypagestyle{plain}{\fancyhf{}\fancyfoot[C]{\small\thepage}}
\numberwithin{equation}{section}
\theoremstyle{plain}
\newtheorem{theorem}{Theorem}[section]
\newtheorem{proposition}[theorem]{Proposition}
\newtheorem{lemma}[theorem]{Lemma}
\newtheorem{corollary}[theorem]{Corollary}
\theoremstyle{definition}

\newtheorem{example}[theorem]{Example}
\theoremstyle{remark}
\newtheorem{remark}[theorem]{Remark}
\setlist{topsep=4pt,itemsep=2pt,leftmargin=*}
\newcolumntype{P}[1]{>{\raggedright\arraybackslash}p{#1}}
\newcolumntype{Y}{>{\raggedright\arraybackslash}X}
\newcommand{\pstep}[1]{\par\smallskip\noindent\textit{#1.}\enspace}
\newcommand{\keepstatement}{\interlinepenalty=1000 }
\AtBeginEnvironment{theorem}{\keepstatement}\AtBeginEnvironment{lemma}{\keepstatement}
\AtBeginEnvironment{proposition}{\keepstatement}\AtBeginEnvironment{corollary}{\keepstatement}
\newtheorem{mainthm}{Theorem}

\AtBeginEnvironment{mainthm}{\keepstatement}
\allowdisplaybreaks[2]
\newcommand{\N}{\mathbb N}
\newcommand{\R}{\mathbb R}
\newcommand{\T}{\mathbb T}
\newcommand{\Z}{\mathbb Z}
\newcommand{\E}{\mathbb E}
\newcommand{\UMD}{\mathrm{UMD}}
\newcommand{\SP}{\mathrm{SP}}
\newcommand{\pack}{\mathrm{pack}}
\newcommand{\ct}{\mathrm{cot}}
\newcommand{\typ}{\mathrm{type}}
\newcommand{\FT}{\mathrm{FT}}
\newcommand{\loc}{\mathrm{loc}}
\newcommand{\mc}{\mathrm{mc}}

\newcommand{\dist}{\operatorname{dist}}
\newcommand{\norm}[1]{\left\|#1\right\|}
\newcommand{\one}{\mathbf{1}}

\newcommand{\calU}{\mathcal U}
\newcommand{\calC}{\mathcal C}
\DeclareMathOperator{\sgn}{sgn}
\hypersetup{pdftitle={When Do Vector-Valued Fourier Series Converge Almost Everywhere?},pdfauthor={Veli Shakhmurov and Rishad Shahmurov},pdfsubject={UMD and superreflexivity criteria},pdfkeywords={UMD, Carleson theorem, martingale cotype, single-tile packing}}

\begin{document}
\thispagestyle{plain}
\begin{center}
{\LARGE\bfseries When Do Vector-Valued Fourier Series\\[3pt] Converge Almost Everywhere?\par}
\vspace{12pt}
{\large Veli Shakhmurov\enspace and\enspace Rishad Shahmurov\par}
\vspace{6pt}
{\small 15 December 2026\par}
\end{center}
{\let\thefootnote\relax\footnote{Corresponding author: Rishad Shahmurov. Authors' addresses are at the end of the paper.}}\addtocounter{footnote}{-1}
\begin{abstract}
For $1<p<\infty$, the Fourier series of every $f\in L^p(\T;X)$ converges almost everywhere in the norm of $X$ if and only if $X$ is UMD. Di Plinio proved sufficiency. We prove that even convergence in measure along any fixed infinite set of indices, tested only on continuous functions, forces UMD. If $X$ fails UMD, a generic $f$ has a subsequence along which the norms of its partial sums tend to infinity almost everywhere. How much of this geometry is visible in individual Fourier packets? Using Di Plinio's truncated counting theorem, we show that a finite single-tile packing exponent is equivalent to superreflexivity. We construct two Banach lattices with identical sets of packing exponents. Universal almost-everywhere convergence holds in exactly one of them.
\end{abstract}

\setcounter{tocdepth}{1}
{\small\tableofcontents}

\section{Convergence and counting}\label{sec:intro}

In 1966 Carleson \cite{Carleson} proved that the Fourier series of every square-integrable function on the circle converges almost everywhere. Hunt \cite{Hunt} extended the theorem to $L^p$ for $1<p<\infty$. What happens when the Fourier coefficients are vectors? Testing against individual linear functionals gives scalar convergence. We ask for convergence in norm.

Let $X$ be a complex Banach space. On $\T=\R/\Z$, with normalized Lebesgue measure, write
\[
 \widehat f(k)=\int_{\T} f(t)e^{-2\pi i kt}\,dt,\qquad
 S_N f(x)=\sum_{k=-N}^{N}\widehat f(k)e^{2\pi i kx}.
\]
The space $X$ is \emph{UMD} if changing signs in a finite sum of $X$-valued martingale differences increases its $L^p$ norm by at most a fixed factor, uniformly over all such sums and signs. This property for one $1<p<\infty$ implies it for all. Convergence of vector-valued series below always means convergence in norm.

\begin{mainthm}[Fourier convergence]\label{thm:qual}
Fix $1<p<\infty$. Then
\[
 \boxed{\quad
 X\text{ is UMD}
 \quad\Longleftrightarrow\quad
 \begin{gathered}
 S_N f(x)\longrightarrow f(x)\ \text{for almost every }x\\
 \text{for every } f\in L^p(\T;X).
 \end{gathered}\quad}
\]
The equivalence remains true with convergence in measure in place of almost-everywhere convergence, even if $N$ runs only through an arbitrary fixed infinite set $\mathcal N\subset\N$. In this form $L^p(\T;X)$ may be replaced by the continuous functions $C(\T;X)$ or by $L^1(\T;X)$.
\end{mainthm}

Di Plinio \cite[Corollary A.1]{DP} proved the forward implication. We prove the converse on the circle under the weaker hypothesis and describe the behaviour of typical partial sums when UMD fails. The forward implication for $L^1(\T;X)$ follows from the weak type $(1,1)$ of the Hilbert transform; Theorem~\ref{thm:continuous} gives both endpoint forms.

\subsection{How the two directions arose}
Rubio de Francia \cite{Rubio} proved convergence for UMD lattices. Hyt\"onen and Lacey \cite{HL} proved the Fourier maximal inequality for \emph{intermediate UMD spaces} $[B,H]_\theta$, where $B$ is UMD, $H$ is Hilbert and $0<\theta<1$. They also proved that almost-everywhere convergence of all $L^p$ Fourier integrals on the line forces UMD when the two frequency endpoints tend independently to opposite infinities \cite[Proposition 2.1]{HL}.

This left two questions. Is every UMD space isomorphic to such an interpolant? Does every UMD space have almost-everywhere Fourier convergence?

Conditional on the nonrepresentation theorem of \cite{SS}, the Kalton--Peck space $Z_2$ answers the first question negatively. It is UMD and its Fourier series do converge in the sense of Theorem~\ref{thm:qual}.

Chang, Jiao, Os\k{e}kowski and Wu \cite{CJOW} established a variation estimate for Walsh--Fourier series in every UMD space. For ordinary Fourier series, Di Plinio \cite{DP} answered the second question affirmatively by proving the Carleson maximal inequality for the full UMD class. Our converse uses neither result. It allows only symmetric cutoffs and even permits observations as sparse as $N=2^{2^j}$.

\subsection{What failure looks like}
Fix any infinite set $\mathcal N$ of positive integers. If $X$ fails UMD, then for a dense $G_\delta$ set of $f\in L^p(\T;X)$ there are two increasing subsequences in $\mathcal N$ such that
\begin{equation}\label{eq:two_limits}
 S_{M_j}f(x)\longrightarrow f(x)
 \quad\text{and}\quad
 \norm{S_{N_j}f(x)}_X\longrightarrow\infty
 \quad\text{for almost every }x .
\end{equation}
The subsequences may depend on $f$ and work simultaneously for almost every $x$. We use \emph{generic} for a property holding on a set containing a dense $G_\delta$. Section~\ref{sec:qual} proves this assertion and shows exactly how much averaging of consecutive partial sums removes the obstruction. The same holds for a dense $G_\delta$ set of continuous functions in the uniform norm. For $X=L^1(\T)$ the divergence can even be made uniform on the whole circle (Example~\ref{ex:wholecircle}).

\subsection{What can one see in a single packet?}
A proof of the maximal inequality must control many frequency cutoffs at once. One of its ingredients counts individual large pieces of the Fourier transform. A \emph{tile} pairs a spatial interval $I$ with a frequency interval of length $1/|I|$. Informally, a tile is large at height $\lambda$ if a smooth frequency projection is of size at least $\lambda$ near $I$. Spatial intervals may repeat, so their total length counts multiplicities.

For $\norm f_X\leq\one_F$, Di Plinio's single-tile estimate $\SP_q$ bounds the total length of any strongly disjoint family $\calU$ of such tiles by
\[
 \sum_{u\in\calU}|I_u|\le C\lambda^{-q}|F|.
\]
Section~\ref{sec:tiles} gives the precise size and separation conditions. Recall that $X$ is \emph{superreflexive} if it admits an equivalent uniformly convex norm.

\begin{mainthm}[Fourier packing]\label{thm:packing}
For the single tiles of \cite[Definition 2.5]{DP},
\begin{equation*}
 \boxed{\quad X\text{ is superreflexive}
 \quad\Longleftrightarrow\quad
 \SP_q(X)\text{ holds for some finite }q\ge2.\quad}
\end{equation*}
In fact, $\SP_q(X)$ implies martingale cotype $s$ for every $s>q$.
\end{mainthm}

Di Plinio proved the packing estimate for UMD spaces \cite[Theorem B]{DP}. We retain his truncated counting theorem and replace the step that uses UMD by a sum over frequency annuli. In the reverse direction the packing estimate itself controls the annuli. This common estimate is the reason superreflexivity appears in Theorem~\ref{thm:packing}.

Every UMD space is superreflexive. The converse fails, as shown by Pisier \cite{PisierEx} and, for lattices, Bourgain \cite{Bourgain}. Even knowing \emph{every} admissible packing exponent does not settle the convergence question. Theorem~\ref{thm:spectra} gives this pair using Qiu's examples \cite{Qiu}.
\begin{center}
\small
\renewcommand{\arraystretch}{1.15}
\begin{tabular}{@{}lcc@{}}
\toprule
Range space & Admissible $q$ for $\SP_q$ & Fourier series in $L^p(\T;X)$\\
\midrule
$Y_2$ & $(2,\infty)$ & Convergence a.e.\ for every $f$\\
$Q_2$ & $(2,\infty)$ & Both limits in \eqref{eq:two_limits} for generic $f$\\
\bottomrule
\end{tabular}
\end{center}

\subsection{Plan of the paper}
The proof of Theorem~\ref{thm:qual}, in Section~\ref{sec:qual}, can be read independently of the rest of the paper. Sections~\ref{sec:tiles} and~\ref{sec:packingproof} prove Theorem~\ref{thm:packing}. Section~\ref{sec:consequences} describes the sharp results through examples. The appendices supply the scale comparison and the quantitative proofs.

\section{Why convergence forces UMD}\label{sec:qual}

The usual route from partial sums to UMD uses a uniform operator norm bound. Convergence in measure gives no such bound directly. We instead argue by contraposition. If $X$ fails UMD, we will construct arbitrarily small polynomials whose partial sums are arbitrarily large on almost the entire circle.

\subsection{One edge of a symmetric interval}
For a trigonometric polynomial $g$ write $P_{\leq0}g$ for the sum of its nonpositive frequencies. With $e_M(x)=e^{2\pi iMx}$, the elementary identity
\begin{equation}\label{eq:mod}
 S_M(e_M g)=e_M P_{\leq0}g\qquad (M\ge\deg g)
\end{equation}
explains why symmetric partial sums suffice. The right endpoint of $[-M,M]$ cuts the shifted spectrum at the original frequency zero. The left endpoint lies beyond the entire shifted spectrum. We can choose $M$ as far out in $\mathcal N$ as we wish.

The periodic Hilbert transform $H$ has multiplier $-i\sgn k$ and principal-value kernel $\cot(\pi x)$. On polynomials,
\[
 H=i(2P_{\leq0}-I-P_0),\qquad P_0g=\int_\T g.
\]
We use the classical equivalence between UMD and boundedness of the Hilbert transform on one $L^s$, $1<s<\infty$ \cite{Burkholder,Bourgain,HNVW}.

\begin{lemma}[A quantile test]\label{lem:quantile}
Let $1<p<\infty$. If there is $L<\infty$ such that
\begin{equation}\label{eq:quantile}
 |\{\norm{Hf}_X>L\norm f_{L^p(\T;X)}\}|\leq 2^{-8}
\end{equation}
for every finite-tensor smooth function $f$, then $H$ is bounded on $L^s(\T;X)$ for every $s>p$. In particular, $X$ is UMD.
\end{lemma}
We prove Lemma~\ref{lem:quantile} at the end of this section. Its essential point is that one can rescale the same exceptional-measure bound to each dyadic subinterval.

\subsection{From a small exceptional set to almost the entire circle}
\begin{lemma}[Small inputs with large projections]\label{lem:amplify}
Suppose that $X$ fails UMD. For every $R,\delta>0$ and $0<\varepsilon<1$ there is an $X$-valued trigonometric polynomial $g$ such that
\[
 \norm g_p<\delta,\qquad
 |\{x:\norm{P_{\leq0}g(x)}_X>R\}|>1-\varepsilon.
\]
\end{lemma}
\begin{proof}
Fix $\eta=2^{-10}$. For every $A,\rho>0$ there exists a polynomial $h$ with
\begin{equation}\label{eq:smallinput}
 \norm h_p<\rho,\qquad
 |\{x:\norm{P_{\leq0}h(x)}_X>A\}|>\eta .
\end{equation}
Indeed, if this failed for some $A,\rho$, scaling would give a bound by $2A\norm h_p/\rho$ outside a set of measure at most $\eta$ for every polynomial. Markov's inequality bounds $\norm{h(x)}_X$ by $\eta^{-1/p}\norm h_p$ outside another set of measure at most $\eta$. Since $\norm{P_0 h}\le\norm h_p$, the identity for $H$ gives \eqref{eq:quantile} on polynomials. Fourier approximation of finite-tensor smooth functions, including their transforms, gives the same estimate there with a slightly larger threshold. Lemma~\ref{lem:quantile} would imply UMD.

Choose $m$ with $(1-\eta)^m<\varepsilon/2$ and use \eqref{eq:smallinput} with $\rho=\delta/m$ and $A$ to be chosen. Take independent uniform translations $t_i\in\T$ and independent uniform complex phases $z_i$, independent also of the translations. Put
\[
 g(x)=\sum_{i=1}^m z_i h(x-t_i).
\]
Always $\norm g_p<\delta$. At a fixed $x$ the probability that all translated projections have norm at most $A$ is less than $\varepsilon/2$. Otherwise choose the first large term using the translations alone. Conditional on the translations and all other phases, the sum has the form $zv+w$ with $\norm v>A$. The phases for which $\norm{zv+w}\le R$ have normalized arc measure $O(R/A)$, since any two of them are at distance at most $2R/A$. Choosing $A$ sufficiently large and integrating in $x$ proves the assertion by Fubini's theorem.
\end{proof}

\subsection{The dichotomy}
\begin{theorem}[Generic divergence]\label{cor:divergence}
If $X$ fails UMD, then \eqref{eq:two_limits} holds for a dense $G_\delta$ set of $f\in L^p(\T;X)$, for every fixed infinite $\mathcal N\subset\N$.
\end{theorem}
\begin{proof}
For each $j\ge1$ consider the following two open sets in $L^p(\T;X)$,
\begin{align*}
 \mathcal U_j&=\bigcup_{\substack{N\in\mathcal N\\N>j}}
 \{f:|\{\norm{S_N f}_X>j\}|>1-2^{-j}\},\\
 \mathcal V_j&=\bigcup_{\substack{N\in\mathcal N\\N>j}}
 \{f:\norm{S_N f-f}_p<2^{-j}\}.
\end{align*}
Each $S_N$ is a continuous finite Fourier projection, and the measure of a strict superlevel set is lower semicontinuous for convergence in measure. This proves openness. Every polynomial belongs to every $\mathcal V_j$, so these sets are dense.

To see that $\mathcal U_j$ is dense, start from a polynomial $P$ and a radius $\delta>0$. Take $g$ from Lemma~\ref{lem:amplify} with $R=j+\norm P_\infty$ and $\varepsilon=2^{-j}$. Choose $N\in\mathcal N$ larger than $j$ and both degrees. By \eqref{eq:mod},
\[
 S_N(P+e_N g)=P+e_N P_{\leq0}g.
\]
Thus $P+e_Ng\in\mathcal U_j$ and its distance to $P$ is less than $\delta$.

Baire's theorem gives a dense $G_\delta$ in the intersection of all these sets. Choose one witness for each $j$ from each family and pass to increasing subsequences. The exceptional measures for $\mathcal U_j$ are summable. The $p$th powers of the approximation errors for $\mathcal V_j$ are summable in integral. Both conclusions in \eqref{eq:two_limits} follow.
\end{proof}

\begin{proof}[Proof of Theorem~\ref{thm:qual}]
If $X$ is UMD, Di Plinio \cite[Corollary A.1]{DP} gives
\begin{equation}\label{eq:maximal}
 \left\|\sup_{N\ge0}\norm{S_N f(\cdot)}_X\right\|_{L^p(\T)}
 \lesssim_{p,X}\norm f_{L^p(\T;X)} .
\end{equation}
For a polynomial $P$, the limit superior of $\norm{S_N f-f}_X$ is at most $\sup_N\norm{S_N(f-P)}_X+\norm{f-P}_X$. Approximation in $L^p$ gives almost-everywhere convergence, hence convergence in measure along any fixed $\mathcal N$.

Conversely, suppose $X$ fails UMD. For a generic $f$ the second limit in \eqref{eq:two_limits} implies, for every finite $A>0$,
\begin{equation}\label{eq:escape}
 \sup_{N\in\mathcal N}|\{x:\norm{S_Nf(x)}_X>A\}|=1.
\end{equation}
A sequence converging in measure to a finite function is bounded in probability. This contradicts \eqref{eq:escape}.
\end{proof}

In fact, the following condition already forces UMD. For each $f$ there are $A_f<\infty$ and $\delta_f>0$ such that
\begin{equation}\label{eq:tight}
 |\{x:\norm{S_N f(x)}_X\le A_f\}|\ge\delta_f
 \quad\text{for every }N\in\mathcal N .
\end{equation}
The sets may change with $N$. By \eqref{eq:escape} it suffices that \eqref{eq:tight} hold on a nonmeagre set of functions. Boundedness in probability asks for more, namely that the supremum in \eqref{eq:escape} tend to zero as $A\to\infty$.

\subsection{How much averaging removes the obstruction?}
A familiar way to improve convergence is to average consecutive partial sums. For integers $h_N\ge1$ define
\[
 A_N f=\frac1{h_N}\sum_{k=0}^{h_N-1}S_{N+k} f.
\]
\begin{corollary}[Averaging consecutive sums]\label{cor:windows}
Fix $1<p<\infty$. If $\liminf_{N\to\infty}h_N/N=0$, then almost-everywhere convergence $A_N f\to f$ for all $f\in L^p(\T;X)$ is equivalent to UMD. The same is true for convergence in measure. If $\liminf_{N\to\infty}h_N/N>0$, almost-everywhere convergence holds for every Banach space $X$.
\end{corollary}
For instance, averaging $\lceil\sqrt N\rceil$ consecutive sums still detects UMD, while averaging $N$ sums works in every Banach space.
\begin{proof}
When $X$ is UMD, average the convergent sequence given by Theorem~\ref{thm:qual}. For the converse take an infinite $\mathcal N$ along which $h_N/N\to0$. For each fixed polynomial $g$ and all sufficiently large $N\in\mathcal N$,
\begin{equation}\label{eq:gap}
 S_{N+k}\big(e_N g(h_N\cdot)\big)(x)
 =e_N(x)(P_{\leq0}g)(h_N x),\qquad 0\le k<h_N .
\end{equation}
Indeed, $N+h_N j$ lies in $[-N-k,N+k]$ precisely for the nonpositive frequencies $j$ of $g$, since $h_N\deg g\le N$. Dilation by the integer $h_N$ preserves Haar measure. Thus the proof of density of $\mathcal U_j$ applies with $A_N$ in place of $S_N$ and the perturbation in \eqref{eq:gap}. For non-UMD $X$, the averages have a subsequence tending to infinity in norm almost everywhere for a generic $f$.

In the other case put $\sigma_m=m^{-1}\sum_{j=0}^{m-1}S_j$. Then
\[
 A_N f=\left(1+\frac{N}{h_N}\right)\sigma_{N+h_N}f
              -\frac{N}{h_N}\sigma_N f .
\]
The coefficients are bounded and sum to one. The Fej\'er means converge to $f$ at its Lebesgue points in every Banach space. Indeed their positive kernels are bounded by $C m(1+m|t|)^{-2}$ on $[-1/2,1/2]$, so the usual approximate identity argument applies to $\norm{f(x-t)-f(x)}_X$. This proves the claim.
\end{proof}

\subsection{Maximal estimates on the line}
On $\R$ use $\widehat f(\xi)=(2\pi)^{-1}\int_\R f(x)e^{-ix\xi}\,dx$ and, initially on finite-tensor Schwartz functions, set
\[
 \calC f(x)=\sup_{a\in\R}
 \left\|\int_{-\infty}^{a}\widehat f(\xi)e^{ix\xi}\,d\xi\right\|_X .
\]
\begin{corollary}[Maximal inequalities on the circle and the line]\label{cor:carleson}
For each $1<p<\infty$, both \eqref{eq:maximal} and the boundedness of $\calC$ from $L^p(\R;X)$ to $L^p(\R)$ are separately equivalent to UMD.
\end{corollary}
\begin{proof}
Sufficiency is \cite[Theorem A and Corollary A.1]{DP}. For necessity on the circle use Theorem~\ref{thm:qual}. On the line fixing $a=0$ gives the negative half-line projection $P_-$, and the Hilbert transform is $i(2P_--I)$. The same characterization holds for the full family of maximally modulated H\"ormander--Mihlin multipliers in \cite[Theorem A.2]{DP}, since the class contains $\one_{(-\infty,0)}$.
\end{proof}

\Needspace{16\baselineskip}
\subsection{Continuous and integrable inputs}
\begin{theorem}[Continuous and integrable tests]\label{thm:continuous}
Fix an infinite $\mathcal N\subset\N$ and integers $h_N\ge1$. Take limits through $\mathcal N$ and put
\[
 B_N(f,x)=\operatorname{conv}\{S_{N+k}f(x):0\le k<h_N\},\qquad
 A_N f=h_N^{-1}\sum_{k=0}^{h_N-1}S_{N+k}f .
\]
The following are equivalent.
\begin{enumerate}[label=\textup{(\roman*)}]
\item $X$ is UMD or $\liminf h_N/N>0$.
\item $A_N f\to f$ in measure for every $f\in L^1(\T;X)$.
\item $\dist(f(x),B_N(f,x))\to0$ in measure for every $f\in C(\T;X)$.
\end{enumerate}
If \textup{(i)} fails, a dense $G_\delta$ set in $C(\T;X)$ with the uniform norm has two increasing subsequences in $\mathcal N$ such that
\[
 \max_{0\le k<h_{M_j}}\norm{S_{M_j+k}f-f}_\infty\to0,\qquad
 \dist(0,B_{N_j}(f,x))\to\infty\quad\text{for almost every }x.
\]
In particular, for $h_N=1$ either convergence-in-measure test is equivalent to UMD.
\end{theorem}
\begin{proof}
\pstep{Step 1: uniformly small polynomials}
Lemma~\ref{lem:amplify} holds with $\norm g_\infty<\delta$. To see this, suppose instead that there is $L<\infty$ with
\[
 |\{\norm{Hu}>L\norm u_\infty\}|\le2^{-10}
\]
for every trigonometric polynomial $u$. We show that $X$ is UMD, by a Calder\'on--Zygmund decomposition. For a finite-tensor smooth $f$ with $\norm f_1=1$, take the maximal dyadic intervals $I$ where the average of $\norm f$ exceeds $b=2^{12}$. Replace $f$ by its mean there to get $v$. Then $\norm v_\infty\le2b$, $\sum_I |I|\le1/b$ and $f-v=\sum_I b_I$ with each $b_I$ supported on $I$, of mean zero, and $\sum_I\norm{b_I}_1\le2$. Fej\'er approximation gives $|\{\norm{Hv}>2bL\}|\le 2^{-10}$, since the transforms of the approximants converge in $L^2$ in the fixed finite-dimensional range by scalar theory. Kernel cancellation gives
\[
 \int_{\T\setminus\bigcup_I3I}\norm{H(f-v)}\le C\sum_I\norm{b_I}_1\le2C.
\]
Indeed, subtract the kernel at the centre of $I$ and integrate the bound $C|I|/d(x,c(I))^2$ outside $3I$, with $d$ circle distance. For countably many intervals pass from finite sums by $L^2$ convergence in the same range. Markov's inequality at height $2^{11}C$ and $2^{-10}+3/b+2^{-10}<2^{-8}$ give \eqref{eq:quantile} with $p=2$ after rescaling, since $\norm f_1\le\norm f_2$. Lemma~\ref{lem:quantile} gives UMD.

Consequently if $X$ fails UMD, \eqref{eq:smallinput} holds with $\norm h_\infty<\rho$ and $\eta=2^{-10}$ by scaling and $H=i(2P_{\le0}-I-P_0)$. The translation and phase argument of Lemma~\ref{lem:amplify} preserves the required uniform bound.

\pstep{Step 2: all choices at once}
When (i) fails, restrict to a subsequence along which $h_N/N\to0$. In the proof of Theorem~\ref{cor:divergence}, work in $C(\T;X)$ and replace the two tests defining $\mathcal U_j,\mathcal V_j$ by
\[
 |\{x:\dist(0,B_N(f,x))>j\}|>1-2^{-j},\qquad
 \max_{0\le k<h_N}\norm{S_{N+k}f-f}_\infty<2^{-j}.
\]
For fixed $N$ the distance changes by at most the largest change of the finitely many partial sums. Hence both unions are open. Polynomials give density for the second union. For the first, perturb a polynomial $P$ by $e_Ng(h_N\cdot)$ with $g$ from the uniform version of Lemma~\ref{lem:amplify}, $R=j+\norm P_\infty$ and $\varepsilon=2^{-j}$. By \eqref{eq:gap} the whole convex hull is a singleton for this input once $N$ is sufficiently large. This proves density. Baire's theorem and summability of $2^{-j}$ give the asserted subsequences and contradict (iii).

\pstep{Step 3: the integrable endpoint}
If $\liminf h_N/N>0$, the Fej\'er formula in Corollary~\ref{cor:windows} gives convergence in $L^1$. If $X$ is UMD, $H$ is weak $(1,1)$ on $L^1(\T;X)$ by the decomposition above at height $\alpha>\norm f_1$ \cite{HNVW}. Indeed, $|\bigcup_I 3I|\le3\norm f_1/\alpha$, the bad part has the same integral bound with right side $2C\norm f_1$, and $\norm v_2^2\le2\alpha\norm f_1$ allows the $L^2$ estimate on the good part. Smaller heights are immediate. Thus $P_{\le0},P_{>0},P_{<0}$ are weak $(1,1)$, and so are the $S_N$ uniformly by taking the difference of two modulated projections. With $M_n f=e_n f$ and $h=h_N$,
\[
 A_N=S_N+M_NP_{>0}\sigma_h M_{-N}+M_{-N}P_{<0}\sigma_h M_N .
\]
Indeed, the multipliers at $\pm(N+j)$ for $j\ge1$ are $(1-j/h)_+$. The Fej\'er means contract $L^1$, so the three terms give a uniform weak $(1,1)$ bound by a union bound. Polynomial approximation gives (ii), which implies (iii).
\end{proof}

\begin{example}[Divergence on the whole circle]\label{ex:wholecircle}
Let $X=L^1(\T)$ and suppose $\liminf_{N\in\mathcal N}h_N/N=0$. A dense $G_\delta$ set of $f\in C(\T;X)$ has two increasing subsequences in $\mathcal N$ with
\[
 \max_{0\le k<h_{M_j}}\norm{S_{M_j+k}f-f}_\infty\to0,\qquad
 \inf_{x\in\T}\dist(0,B_{N_j}(f,x))\to\infty .
\]
For $h_N=1$, the partial sums $S_{M_j}f$ converge to $f$ uniformly, while the norm of $S_{N_j}f(x)$ tends to infinity uniformly on the whole circle.
\end{example}
\begin{proof}
Let $F_m(u)=\sum_{|k|<m}(1-|k|/m)e^{2\pi iku}$ be the Fej\'er kernel and put $g_m(t)(s)=F_m(t-s)$. Positivity and unit mass give $\norm{g_m(t)}_X=1$ for every $t$. In the variable $t$,
\[
 (P_{\le0}g_m)(t)(s)=\sum_{j=0}^{m-1}(1-j/m)e^{2\pi ij(s-t)} .
\]
Pair with the translated sawtooth $b(s-t)$, where $b(u)=1-2u$ for $0\le u<1$. It has mean zero, $\norm b_\infty\le1$ and $\int_0^1b(u)e^{2\pi iju}\,du=i/(\pi j)$ for $j\ge1$. Hence, for every $t$,
\[
 \norm{(P_{\le0}g_m)(t)}_X\ge\frac1\pi\Big(\sum_{j=1}^{m-1}\frac1j-\frac{m-1}m\Big)\longrightarrow\infty .
\]
In Step 2 of the proof of Theorem~\ref{thm:continuous}, perturb a polynomial by $e_N(\rho/2)g_m(h_N\cdot)$ with $m$ large, and replace the first test by $\inf_x\dist(0,B_N(f,x))>j$. For continuous $f$ the distance is continuous in $x$ and changes uniformly in $x$ with $f$, so these sets are open. By \eqref{eq:gap} they are dense. Intersect with the second family as before.
\end{proof}

\begin{remark}[The order of choices]
Theorem~\ref{thm:continuous} concerns widths fixed before the function. For a fixed $f\in C(\T;X)$ let $\eta_N=\sup_{m\ge N}\norm{\sigma_m f-f}_\infty$ and $h_N=\max(1,\lceil N\sqrt{\eta_N}\rceil)$. Then $h_N/N\to0$, yet the Fej\'er formula in the proof of Corollary~\ref{cor:windows} gives $\norm{A_N f-f}_\infty\le\eta_N+2\sqrt{\eta_N}\to0$ in every Banach space.
\end{remark}

\subsection{Proof of the quantile lemma}
The passage from one quantile to an integral estimate uses the local oscillation method of Lerner \cite{Lerner}. See also Lorist \cite{Lorist} and Lerner, Lorist and Ombrosi \cite{LLO}. We include the argument because rescaling a periodic singular integral is the only analytic step in the converse.

\begin{proof}[Proof of Lemma~\ref{lem:quantile}]
Let $M$ be the uncentered scalar maximal function on the circle and set $M_pf=(M(\norm f_X^p))^{1/p}$.

\pstep{Step 1: one quantile on every dyadic interval}We first show that each dyadic interval $I\subset\T$ admits a vector $c_I\in X$ for which
\begin{equation}\label{eq:local}
 |\{x\in I:\norm{Hf(x)-c_I}_X>a_I\}|\leq |I|/8,
 \qquad a_I=C(1+L)\inf_I M_pf.
\end{equation}
The constant $C$ is absolute up to $p$. If $|I|\geq1/16$, use \eqref{eq:quantile} with $c_I=0$, noting that $\norm f_p\leq \inf_I M_pf$. For smaller $I$, write $f=f_0+f_1$ with $f_0=\chi f$, where $0\leq\chi\leq1$ is smooth, equals one on $2I$, and is supported in $3I$. Put $l=|I|$, $c=c(I)$, and let $g(v)=f_0(c+4lv)$ on $-1/2\leq v<1/2$, extended periodically. Its support is inside $|v|<3/8$, and
\[
 \norm g_p=(4l)^{-1/p}\norm{f_0}_p
 \leq (3/4)^{1/p}\inf_I M_pf.
\]
For $x=c+4lw\in I$, the difference between $Hf_0(x)$ and $Hg(w)$ is integration against
\[
 4l\cot(4\pi l(w-v))-\cot(\pi(w-v)).
\]
On the relevant set $|w-v|\leq1/2$ this kernel, with its removable singularity filled in, is bounded uniformly in $l$. Thus the difference is $O(\inf_I M_pf)$, while \eqref{eq:quantile} bounds the exceptional set from $Hg$ by $4l\,2^{-8}$. For $f_1$ choose $c_I=Hf_1(c)$. The distance from $I$ to the support of $f_1$ is at least $l/2$. The bound on the derivative of the cotangent kernel and summation over dyadic annuli give
\[
 \sup_{x\in I}\norm{Hf_1(x)-Hf_1(c)}_X
 \lesssim \sum_{j\geq0}2^{-j}\frac{1}{|2^{j+2}I|}\int_{2^{j+2}I}\norm f_X
 \lesssim \inf_I M_pf.
\]
Here dilates that cover the circle are interpreted as the whole circle, and the sum may be stopped at that scale. This proves \eqref{eq:local}.

\pstep{Step 2: stopping intervals}For each $I$ denote the exceptional set in \eqref{eq:local} by $B_I$. Starting with $I=\T$, select the maximal proper dyadic subintervals $J\subset I$ satisfying $|J\cap B_I|>|J|/4$. Their union has measure at most $|I|/2$, and they cover $B_I$ up to null sets. By maximality and the doubling of a dyadic parent,
\[
 |J\cap B_I|\leq |J|/2,\qquad |B_J|\leq |J|/8.
\]
A point outside both bad sets therefore gives $\norm{c_J-c_I}_X\leq a_I+a_J$. Repeat the selection within each $J$. If $\mathcal S$ is the family obtained and $E_I$ is the part of $I$ not covered by its selected children, the $E_I$ are disjoint and $|E_I|\geq |I|/2$. The set of points lying in an infinite chain has measure zero. Telescoping along the remaining finite chains, using $c_\T=0$, yields
\[
 \norm{Hf(x)}_X\leq 2\sum_{I\in\mathcal S} a_I\one_I(x)
 \quad\text{a.e.}
\]
\pstep{Step 3: duality}For $h\geq0$ scalar, integrate against $h$. Since both $M_pf$ and $Mh$ dominate their respective infimum or average on $E_I$,
\begin{align*}
 \int_\T \norm{Hf}_Xh
 &\leq 2\sum_{I\in\mathcal S}a_I\int_Ih
 \lesssim (1+L)\sum_{I\in\mathcal S}\int_{E_I} M_pf\,Mh\\
 &\leq C(1+L)\int_\T M_pf\,Mh.
\end{align*}
For $s>p$ the scalar maximal theorem bounds the last integral by $C_{p,s}(1+L)\norm f_s\norm h_{s'}$. Duality and density give the asserted bound on $H$, and the classical Hilbert-transform criterion gives UMD.
\end{proof}

\section{What a single Fourier packet measures}\label{sec:tiles}

A single large Fourier coefficient already forces a tile to be large. To see this with the exact normalization we will place many tiles over the same spatial interval. This simple configuration explains why the exponent in Theorem~\ref{thm:packing} can be much larger than two.

\subsection{Size and separation}
We follow \cite[Sections 2.1--2.4 and Definition 2.5]{DP} on the line. All dyadic spatial lengths are allowed. Write $\langle t\rangle=(1+|t|^2)^{1/2}$ and denote the center of an interval $I$ by $c(I)$.

A unit tile $u=(I_u,\xi_u)$ consists of a dyadic interval of length $l_u$ and a frequency $\xi_u\in\R$. Associate to it the frequency interval
\[
 \omega_u=[\xi_u-(2l_u)^{-1},\xi_u+(2l_u)^{-1}).
\]
Thus $|I_u|\,|\omega_u|=1$. We measure the part of $f$ near $I_u$ with frequency near $\xi_u$ by
\begin{equation}\label{eq:size}
 s(u;f)=\sup_{\zeta\in\mathcal X_{I_u},\ m\in\mathcal M_{\omega_u}}
 \norm{\zeta T_m f}_{L^\infty(\R;X)}.
\end{equation}
Here $T_m$ denotes the Fourier multiplier with scalar symbol $m$. We use the following classes throughout.
\begin{itemize}
\item The frequency cutoff $m\in\mathcal M_{\omega_u}$ is a $C^{130}$ function supported in $\omega_u$ with $|\omega_u|^a\norm{m^{(a)}}_\infty\le1$ for $0\le a\le130$.
\item The positive weight $\zeta\in\mathcal X_{I_u}$ has Fourier support in $[-\varepsilon/l_u,\varepsilon/l_u]$ and is bounded above and below by fixed positive multiples of $\langle(x-c(I_u))/l_u\rangle^{-100}$. The constants and $0<\varepsilon<1/10$ are fixed as in \cite[Section 2.1]{DP}.
\end{itemize}
A finite family is \emph{$\lambda$-heavy} if $s(u;f)\ge\lambda$ for every member. It is \emph{strongly disjoint} if distinct $u,v$ with $l_v\le l_u$ satisfy
\begin{equation}\label{eq:strong}
 |\xi_u-\xi_v|\leq10l_v^{-1}\quad\Longrightarrow\quad I_v\cap 3I_u=\varnothing.
\end{equation}
The property $\SP_q(X)$ requires a constant $C$ such that
\begin{equation}\label{eq:sp}
 \sum_{u\in\calU}|I_u|\leq C\lambda^{-q}|F|
\end{equation}
whenever $F$ has finite measure, $\norm{f(x)}_X\leq\one_F(x)$, and $\calU$ is a $\lambda$-heavy strongly disjoint collection. All assertions are invariant under equivalent norms of $X$.

\subsection{One interval and many frequencies}
\begin{lemma}[One-interval test]\label{lem:onetile}
If $X$ satisfies $\SP_q$, then there is $C_X$ such that every $g\in L^\infty(\T;X)$ satisfies
\begin{equation}\label{eq:localcoeffweak}
 \#\{k\in\Z:\norm{\widehat g(k)}_X>\lambda\}
 \leq C_X\lambda^{-q}\norm g_\infty^q,\qquad \lambda>0.
\end{equation}
\end{lemma}
\begin{proof}
Normalize $\norm g_\infty\leq1$. Let $I=[0,1)$ and $x_0=1/2$. Choose a nonzero even nonnegative smooth symbol $m_0$ supported in $(-1/4,1/4)$, scaled to belong to the admissible class for the frequency interval $[-1/2,1/2)$. Its convolution kernel $K_0$ is real and strictly positive on $[-1/2,1/2]$, by the Fourier integral and positivity of the cosine there. Let $c_0=\min_{|t|\leq1/2}K_0(t)>0$ and fix an admissible weight $\zeta$ for $I$. Define
\[
 f(y)=\begin{cases}
 c_0\,g(2y\bmod1)/K_0(x_0-y),&y\in I,\\
 0,&y\notin I .
 \end{cases}
\]
Then $\norm{f(y)}\leq\one_I(y)$. The tiles $u_k=(I,4\pi k)$ are strongly disjoint since $4\pi>10$. The factor $4\pi$ in the choice of frequencies gives both this separation and exact periodic averaging, and no interaction between different spatial scales occurs. The symbol $m_k(\xi)=m_0(\xi-4\pi k)$ gives the exact identity
\[
 e^{-4\pi ikx_0}T_{m_k}f(x_0)
 =c_0\int_I g(2y)e^{-4\pi iky}\,dy=c_0\widehat g(k).
\]
For any finite set of coefficients of norm larger than $\lambda$, the corresponding tiles are $c_0\zeta(x_0)\lambda$-heavy. Apply \eqref{eq:sp}, take the supremum over finite sets and rescale.
\end{proof}

\subsection{Why an exponent of four can be necessary}
Put $X=\ell_N^{4/3}$ and let $g$ take the successive values $e_1,\ldots,e_N$ on the $N$ equal subintervals of $\T$. Then $\norm g_\infty=1$. For $1\le k\le N/2$, integration on each subinterval gives
\[
 \norm{\widehat g(k)}_{4/3}
 =N^{-1/4}\frac{\sin(\pi k/N)}{\pi k/N}
 \ge\frac2\pi N^{-1/4}.
\]
Normalized disjoint indicators embed these spaces isometrically into $L^{4/3}[0,1]$. If that space satisfies $\SP_q$, Lemma~\ref{lem:onetile} forces $N\lesssim N^{q/4}$. Hence $q\ge4$. This space has martingale cotype two, and its Fourier series converge almost everywhere by Theorem~\ref{thm:qual}. We will see that four is sharp.

\subsection{Two estimates for the proof of Theorem~\ref{thm:packing}}
Let $M$ be the uncentered Hardy--Littlewood maximal operator on the line.
We use two elementary consequences of the kernel and weight assumptions. For every $1\leq s<\infty$,
\begin{equation}\label{eq:sizeL}
 \norm{\zeta T_m f}_\infty\lesssim_s l_u^{-1/s}\norm{\zeta T_m f}_s,
 \qquad s(u;f)\lesssim\inf_{I_u}M(\norm f_X).
\end{equation}
The first follows by convolving $\zeta T_m f$ with a reproducing kernel for its frequency support, of length $O(l_u^{-1})$, and applying H\"older's inequality after modulation. The second follows from the common scalar kernel majorant
\begin{equation}\label{eq:kernel}
 |K_m(x)|\lesssim l_u^{-1}\langle x/l_u\rangle^{-120}
\end{equation}
and summation over annuli centred at $x$, followed by multiplication by $\zeta(x)$. Indeed for $z\in I_u$ the convolution is bounded by $C\langle(x-c(I_u))/l_u\rangle M(\norm f_X)(z)$. These are the size and weighted Bernstein bounds of \cite[(2.1), (4.1)]{DP} in the range used here.

\section{Why packing detects superreflexivity}\label{sec:packingproof}

The common quantity in both directions of Theorem~\ref{thm:packing} is the sum of the $s$th powers of the norms of the frequency pieces of $f$. The comparison with martingale differences uses only scalar kernel estimates.

\subsection{The estimate on frequency annuli}
A Banach space has \emph{martingale cotype} $s\ge2$ if
\begin{equation}\label{eq:mc}
 \left(\sum_{j=1}^m\E\norm{d_j}_X^s\right)^{1/s}
 \leq C\left(\E\norm{\sum_{j=1}^m d_j}_X^s\right)^{1/s}
\end{equation}
for all finite martingale difference sequences. Allowing an initial martingale value changes the constant at most by a fixed factor. By the renorming theorem of Pisier \cite{Pisier75,Pisier}, finite martingale cotype is equivalent to superreflexivity. We recall the same-exponent passage from dyadic to general martingales in Lemma~\ref{lem:dyadic}.

Choose a smooth homogeneous resolution of the identity $(\Delta_j)_{j\in\Z}$ by differences of low-pass cutoffs, with multipliers supported where $2^{j-1}\le|\xi|\le2^{j+1}$.

\begin{lemma}[Martingale cotype and annular analysis]\label{cor:scale}
For $2\leq s<\infty$, $X$ has martingale cotype $s$ if and only if
\begin{equation}\label{eq:annular}
 \sum_j\norm{\Delta_j f}_{L^s(\R;X)}^s\lesssim_X\norm f_{L^s(\R;X)}^s.
\end{equation}
\end{lemma}
\begin{proof}
Replace $\Delta_j$ by the dyadic martingale differences $D_j$. The resulting estimate is precisely the dyadic cotype inequality, by applying it on each initial interval in a finite range of scales. In the other direction extend a dyadic martingale's terminal value on $[0,1)$ by zero to the line and keep the scales of its successive subdivisions. Appendix~\ref{sec:scale} proves the comparison of the two sums and the passage from dyadic to general martingales at the same exponent.
\end{proof}

\subsection{From packing to martingale cotype}
\begin{proposition}[Packing forces martingale cotype]\label{prop:nec}
If $\SP_q(X)$ holds, then $X$ has martingale cotype $s$ for every $s>q$.
\end{proposition}
\begin{proof}
We count the points where each annular piece is large. Splitting each annulus into a fixed number of narrower intervals makes tiles at different scales sufficiently separated in frequency, even if their spatial intervals are nested.

Fix a sufficiently large dyadic $A$ (for example $A\geq128$). Decompose the multiplier of $\Delta_0$ into a finite sum of smooth functions $m_\nu$, $1\leq\nu\leq M_A$, supported in intervals of length $A^{-1}$ about centres $c_\nu$ with $|c_\nu|\geq1/4$. Then
\[
 \Delta_j=\sum_\nu T_{m_\nu(2^{-j}\cdot)}=: \sum_\nu\Delta_{j,\nu}.
\]
For each fixed $\nu$, use tiles of spatial length $A2^{-j}$, frequency $c_\nu2^j$, over every dyadic interval of that length. The multiplier of $\Delta_{j,\nu}$ belongs to a fixed multiple of the admissible class of each such tile, uniformly in $j$. Color the intervals at each scale by their position modulo four. Within a fixed color, same-scale intervals are disjoint from each other's triples. For $j'>j$,
\[
 |c_\nu2^{j'}-c_\nu2^j|\geq \tfrac12|c_\nu|2^{j'}>10 A^{-1}2^{j'}
\]
if $A$ is chosen sufficiently large. Thus every finite subcollection for one color and one $\nu$ is strongly disjoint, including across scales.

If $\norm f_X\leq\one_F$ and $\norm{\Delta_{j,\nu}f(x)}_X>\lambda$ at a point $x$ in one of the spatial intervals, the lower weight bound on that interval implies $s(u;f)\gtrsim\lambda$. The bound is independent of $j$ and $x$. Apply \eqref{eq:sp} to the heavy tiles, then take suprema over finite subcollections and sum over colors and pieces. This yields
\begin{equation}\label{eq:restrictedcount}
 \sum_{j,\nu}|\{x:\norm{\Delta_{j,\nu}f(x)}_X>\lambda\}|
 \lesssim \lambda^{-q}|F|.
\end{equation}
The left side vanishes for $\lambda$ larger than a fixed constant, by the uniform kernel $L^1$ bound and $\norm f_\infty\leq1$. Layer-cake integration gives for every $s>q$,
\[
 \sum_{j,\nu}\norm{\Delta_{j,\nu}f}_s^s\lesssim_s |F|.
\]
This restricted strong-type estimate gives boundedness of the linear analysis map $f\mapsto(\Delta_{j,\nu}f)_{j,\nu}$ from $L^{s,1}(\R;X)$ to $L^s(\R\times\Z\times\{1,\ldots,M_A\};X)$ by decomposition into scalar-norm level sets. Interpolating at two exponents $q<s_0<s<s_1$ gives its strong $L^s$ bound. The interpolation identities for the Bochner Lorentz spaces follow by the same scalar-norm decomposition. Summing the fixed finite number of pieces recovers \eqref{eq:annular}. Apply Lemma~\ref{cor:scale}.
\end{proof}

\subsection{From martingale cotype to a local packing estimate}
\begin{proposition}[Fat trees under martingale cotype]\label{prop:fat}
Suppose $X$ has martingale cotype $s\geq2$, $\norm f_\infty\leq1$, and $\calU$ is a $\lambda$-heavy strongly disjoint collection with
\[
 |\xi_u-\xi_0|\leq\Lambda l_u^{-1},\qquad u\in\calU,\quad \Lambda\geq10.
\]
Then every dyadic $I_0$ satisfies
\begin{equation}\label{eq:fat}
 \sum_{I_u\subset I_0}|I_u|
 \lesssim_{s,X}\Lambda(1+\log\Lambda)^s\lambda^{-s}|I_0|.
\end{equation}
\end{proposition}
In the reverse direction of Theorem~\ref{thm:packing} the main issue is such a family, whose frequencies all lie close to one point relative to their bandwidths. Di Plinio calls it a \emph{fat tree}. His Lemma~5.11 is the only step of the proof of his Theorem~B which uses UMD \cite[Section 5]{DP}. Proposition~\ref{prop:fat} replaces that step, with \eqref{eq:annular} in place of UMD.
\begin{proof}
\pstep{Step 1: tiles near the centre}Modulate by $-\xi_0$ to assume $\xi_0=0$. Tiles with $|\xi_u|\leq4l_u^{-1}$ have pairwise disjoint time intervals. Indeed, for nested intervals $I_v\subset I_u$ their frequency distance is at most $8l_v^{-1}$, violating \eqref{eq:strong}. Their contribution is at most $|I_0|$. Moreover $\lambda\lesssim1$ by \eqref{eq:sizeL}. For the other tiles choose $\zeta_u,m_u$ giving $\norm{\zeta_u T_{m_u}f}_\infty\geq\lambda/2$. By \eqref{eq:sizeL},
\begin{equation}\label{eq:heavylp}
 \lambda^s l_u\lesssim_s\norm{\zeta_u T_{m_u}f}_s^s.
\end{equation}
\pstep{Step 2: one scale, then all scales}At a fixed length $l=2^{-j}$ the supports of all such $m_u$ lie in $\{3\cdot2^j\leq |\xi|\leq2\Lambda 2^j\}$. Choose $\chi_j$ as the sum of the resolution multipliers whose supports meet this annulus, including endpoints. It is one on the annulus and the number of terms is $O(1+\log\Lambda)$. Thus $T_{m_u}g=T_{m_u}T_{\chi_j}g$.

At each spatial interval of length $l$, strong disjointness permits only $O(\Lambda)$ frequencies in the fat-tree band. By \eqref{eq:kernel}, all multipliers have the same integrable majorant at this length. Jensen's inequality with its normalized positive kernel $\kappa_l$ gives
\[
 \norm{T_{m_u}h(x)}_X^s\lesssim_s(\kappa_l*\norm h_X^s)(x).
\]
Summing the weights $|\zeta_u|^s$ over intervals of length $l$ gives at most $C_s\Lambda$ pointwise, by their decay. Integration, with $h=T_{\chi_j}g$, therefore yields
\[
 \sum_{u:l_u=2^{-j}}\norm{\zeta_u T_{m_u}g}_s^s
 \lesssim_s\Lambda\norm{T_{\chi_j}g}_s^s.
\]
Sum in $j$. By the finite number of adjacent annuli, discrete Young's inequality and \eqref{eq:annular},
\begin{equation}\label{eq:fatglobal}
 \sum_u\norm{\zeta_u T_{m_u}g}_s^s
 \lesssim_{s,X}\Lambda(1+\log\Lambda)^s\norm g_s^s
 \qquad(g\in L^s(\R;X)).
\end{equation}
Thus each scale costs at most one factor of $\Lambda$ in multiplicity. The logarithm counts the neighboring annuli, and martingale cotype sums over the scales.

\pstep{Step 3: the part of $f$ far from $I_0$}Apply \eqref{eq:fatglobal} to $g=f\one_{3I_0}$. For $v=f\one_{\R\setminus3I_0}$ and $I_u\subset I_0$, put $L_0=|I_0|$. On $2I_0$ the kernel tail gives $\norm{T_{m_u}v}_X\lesssim(l_u/L_0)^{119}$. Outside $2I_0$ use $\norm{T_{m_u}v}_\infty\lesssim1$ and the decay of $\zeta_u$. Consequently
\[
 \norm{\zeta_u T_{m_u}v}_s^s\lesssim_s l_u(l_u/L_0)^{10}.
\]
There are at most $C\Lambda L_0/l_u$ such tiles at each length. Summation over dyadic lengths bounds the total tail by $C_s\Lambda L_0$. The triangle inequality in power form, \eqref{eq:heavylp}, and the contribution of the disjoint low-frequency tiles now give \eqref{eq:fat}.
\end{proof}

\subsection{From local counts to the whole family}
It remains to separate an arbitrary family into groups of the preceding kind and control the number of groups. We use a stronger separation condition for the representatives.
A collection is $\Lambda$-disjoint in the sense of \cite[(6.2)]{DP} if for distinct $u,v$ with $l_v\leq l_u$ and $I_v\subset\Lambda I_u$ one has $|\xi_u-\xi_v|>\Lambda l_v^{-1}$. Write $N_{\calU}=\sum_{u\in\calU}\one_{I_u}$.

\begin{proposition}[Truncated counting {\cite[Proposition 6.9]{DP}}]\label{prop:dp}
Suppose $X$ has an equivalent complex norm satisfying the Clarkson inequality
\[
 \norm a^{q_0}+\norm b^{q_0}\leq\tfrac12(\norm{a+b}^{q_0}+\norm{a-b}^{q_0}),\quad q_0\geq2.
\]
Fix $1<r<q_0'$. For $\norm f_\infty\leq1$, dyadic $0<\lambda\leq1$, and a power of two $D\geq2$, set $\Lambda=C_2\lambda^{-1}D^4$. If $\calU$ is $\lambda$-heavy and $\Lambda$-disjoint, with $I_u\subset I_0$, then
\begin{equation}\label{eq:trunc}
 \int_{I_0}\min(N_{\calU},D)\lesssim\lambda^{-A_0}\log(D/\lambda)|I_0|,
 \qquad A_0=q_0+2r'+2.
\end{equation}
The constants are independent of $D,\lambda,I_0$ and the collection.
\end{proposition}

We use this proposition as an external theorem. Di Plinio states explicitly in \cite[Section 6.8]{DP} that the truncated estimate applies to every norm satisfying the displayed Clarkson inequality. This is the precise point where the hypothesis on the norm matters.

A finite tile family has depth at most $d$ if for every subfamily contained in a dyadic interval $J$ the counting function is at least $d$ on at most half of $J$. In that case
\begin{equation}\label{eq:depth}
 \sum_{I_u\subset J}|I_u|\leq 2d|J|.
\end{equation}
Indeed, for the counting function of the tiles inside $J$, select maximal dyadic subintervals on which the count is at least $d$. They cover at most half the length. The tiles not contained in a selected interval have counting function at most $d$ everywhere. At a selected child only its strict ancestors can contribute, and their count is bounded by the count at some point of its parent outside the superlevel set. The integral of this part is at most $d|J|$. Repeat inside the selected intervals and sum the geometric series. This is the elementary depth argument of \cite[Lemma 6.2]{DP}.

\begin{proof}[Sufficiency in Theorem~\ref{thm:packing}]
\pstep{Step 1: a norm with Clarkson coefficient one}Let $X$ be superreflexive. Pisier's theorem gives finite martingale cotype $s$ and an equivalent complex norm satisfying a power-type convexity inequality with some coefficient $\delta>0$. To obtain coefficient one, first interchange $a,b$ if needed. For $\norm a\geq\norm b$, the power-mean and Bernoulli inequalities turn $\norm a^{q}+\delta\norm b^q$ into a lower bound $\norm a^{kq}+\norm b^{kq}$ for the mean of the $kq$-th powers, as soon as $k\delta\geq1$. Rotational averaging gives a complex norm if needed. Work throughout in this equivalent norm, so that Proposition~\ref{prop:dp} applies with some $q_0$. Fix its $r$ and $A_0$. Initially take dyadic $0<\lambda\leq1$.

\pstep{Step 2: bounded depth}Choose $D$ to be a power of two comparable to $C\lambda^{-(A_0+1)}$, with a sufficiently large fixed $C$. By \eqref{eq:trunc} and Chebyshev, $\Lambda$-disjoint heavy collections have depth at most $D$. Indeed the estimate for the set where $N_{\calU}\geq D$ is at most $C'\lambda\log(D/\lambda)/C$ times the length, which is at most half for a sufficiently large choice of $C$, uniformly for $0<\lambda\leq1$. This applies equally to all subcollections and dyadic containing intervals. Thus \eqref{eq:depth} controls the total lengths of such collections in each containing interval.

\pstep{Step 3: greedy selection of fat trees}Now start with a strongly disjoint heavy family whose intervals lie in $J$. Greedily select a longest remaining tile $u$, and remove all remaining $v$ with $I_v\subset\Lambda I_u$ and $|\xi_v-\xi_u|\leq\Lambda l_v^{-1}$. The selected tiles form a $\Lambda$-disjoint collection, hence their total length is at most $2D|J|$. Each removed group is a fat tree about $\xi_u$, its intervals have length at most $l_u$ and lie in $\Lambda I_u$. Cover them by at most $\Lambda+2$ dyadic intervals of length $l_u$ and apply Proposition~\ref{prop:fat} to each. Summing the groups gives
\begin{equation}\label{eq:localpacking}
 \sum_{I_v\subset J}|I_v|\lesssim_{s,X}
 \Lambda^2(1+\log\Lambda)^s\lambda^{-s}D|J|.
\end{equation}
Since $D\asymp\lambda^{-(A_0+1)}$ and $\Lambda=C_2\lambda^{-1}D^4$, the right side is at most a fixed constant times $\lambda^{-(s+2+9(A_0+1))}(1+\log(1/\lambda))^s|J|$. This is the reduction of \cite[Lemma 6.3]{DP}, with \eqref{eq:fat} replacing its UMD-dependent input.

\pstep{Step 4: from one interval to the set $F$}Finally suppose $\norm f_X\leq\one_F$. By \eqref{eq:sizeL}, each heavy interval is contained in $\{M\one_F\geq c\lambda\}$. Take the maximal intervals among the spatial intervals of the finite family. They are disjoint, with total length $\lesssim\lambda^{-1}|F|$ by the scalar maximal theorem. Apply \eqref{eq:localpacking} in each, and sum. In particular, \eqref{eq:sp} holds for every $q>s+3+9(A_0+1)$. This nonoptimal power bound is sufficient for the equivalence. General $\lambda>0$ follows by comparison with dyadic thresholds, since the sizes for $\norm f_\infty\leq1$ are uniformly bounded. Together with Proposition~\ref{prop:nec} this proves Theorem~\ref{thm:packing}.
\end{proof}

\section{Can sharper counting recover convergence?}\label{sec:consequences}

Where does the extra geometry in Theorem~\ref{thm:qual} enter? Di Plinio uses UMD again when he sums packets in trees \cite[Lemma 4.2 and Proposition 8.6]{DP}. Theorem~\ref{thm:packing} leaves open whether a sharper count of the individual packets could replace this use of UMD. We show that even the full set of admissible exponents cannot do so.

\subsection{Individual packets and trees}
A Walsh tile on $\R_+\times\R_+$ is a dyadic rectangle $Q=I\times[n/|I|,(n+1)/|I|)$ of area one. Its $L^2$-normalized packet is
\[
 w_Q(t)=|I|^{-1/2}\one_I(t)\,w_n((t-\inf I)/|I|),
\]
where $w_n$ is the $n$th Walsh function in Paley order on $[0,1)$. For a finite pairwise disjoint family $\mathcal A$ write $(W_q)$ for the estimate
\begin{equation}\label{eq:W}
 \sum_{Q\in\mathcal A}\norm{\langle f,w_Q\rangle w_Q}_{L^q(X)}^q
 \leq C^q\norm f_{L^q(X)}^q
\end{equation}
with $C$ independent of the family.

\begin{proposition}[Disjoint Walsh packets {\cite[Theorem 3.2 and proof of Lemma 6.1]{CJOW}}]\label{prop:walsh}
The estimate \eqref{eq:W} holds for some finite $q\ge2$ exactly when $X$ is superreflexive. It implies martingale cotype $q$.
\end{proposition}
\begin{proof}
Theorem 3.2 of \cite{CJOW} identifies the constant-one estimate with
\[
 \left\|\frac{a+b}{2}\right\|^q+\left\|\frac{a-b}{2}\right\|^q
 \leq\frac{\norm a^q+\norm b^q}{2}.
\]
Section~\ref{sec:packingproof} gives this after renorming any superreflexive space for some finite $q$. Conversely, take $Q=I\times[1/|I|,2/|I|)$ over finitely many generations of dyadic subintervals of $[0,1)$. Their frequency intervals are disjoint across scales. The packets are normalized Haar functions, so grouping by generation gives the hypothesis of Lemma~\ref{lem:dyadic}.
\end{proof}

In \eqref{eq:W} we measure each packet separately. In \emph{Walsh tile type} we first sum packets within trees. Chang, Jiao, Os\k{e}kowski and Wu \cite[Theorem 1.4]{CJOW} proved that finite Walsh tile type is equivalent to UMD.

\begin{center}
\small
\renewcommand{\arraystretch}{1.12}
\begin{tabular}{@{}lll@{}}
\toprule
 & Ordinary Fourier system & Walsh system\\
\midrule
Superreflexivity & Finite single-tile exponent & Finite disjoint-packet exponent\\
UMD & Universal a.e.\ convergence & Finite Walsh tile type\\
\bottomrule
\end{tabular}
\end{center}
Each entry is equivalent to the property on the left. The Walsh variation theorem of \cite{CJOW} also implies almost-everywhere convergence for UMD spaces.

\subsection{The role of exponent two}
Let $\mathcal P(X)$ and $\mathcal W(X)$ be the sets of finite $q\ge2$ for which $\SP_q$ and \eqref{eq:W} hold, respectively. Put
\[
 q_{\pack}(X)=\inf\mathcal P(X),\qquad q_W(X)=\inf\mathcal W(X),
\]
with $\inf\varnothing=\infty$. Both sets are upper intervals when nonempty. For $\mathcal P$ use the uniform bound on the sizes for $\norm f_\infty\le1$. For $\mathcal W$ interpolate the coefficient map of Corollary~\ref{cor:interp} with its $L^\infty$ estimate.

\begin{theorem}[The endpoint two characterizes Hilbert space]\label{thm:hilbintro}
For any Banach space $X$ the following conditions are equivalent.
\begin{enumerate}
\item $X$ is isomorphic to a Hilbert space.
\item The Fourier packing estimate $\SP_2(X)$ holds.
\item Fourier coefficients map $L^\infty(\T;X)$ boundedly into weak $\ell^2(\Z;X)$.
\item The Walsh disjoint-packet estimate \eqref{eq:W} holds at two.
\end{enumerate}
\end{theorem}

Weak $\ell^2$ means the counting bound \eqref{eq:localcoeffweak} at $q=2$. In Appendix~\ref{sec:sharp} we turn the equal-step example of Section~\ref{sec:tiles} into a matrix inequality. Transposition yields type two for both $X$ and $X^*$, so Kwapie\'n's theorem applies.

\subsection{An explicit formula for lattices}
Let $p_{\typ}(X)$ and $q_{\ct}(X)$ be the supremal Rademacher type and infimal Rademacher cotype, and $q_{\mc}(X)$ the infimal martingale cotype. A prime denotes the conjugate exponent, with $1'=\infty$.

\begin{theorem}[Optimal indices on lattices]\label{thm:latticeintro}
For every Banach lattice $X$,
\begin{align}
 q_{\pack}(X)=q_W(X)
 &=\max\{q_{\ct}(X),p_{\typ}(X)'\} \label{eq:mainlat}\\
 &=\max\{q_{\mc}(X),p_{\typ}(X)'\}.\notag
\end{align}
For $1<a<\infty$ both packet estimates on $L^a[0,1]$ hold at the optimal exponent $\max(a,a')$, whereas $q_{\mc}(L^a)=\max(2,a)$.
\end{theorem}

The lower bound comes from the one-interval test and Theorem~\ref{thm:packing}. For the upper bound the separation of individual tiles allows interpolation with an arbitrary Banach space at the left endpoint. We may therefore use $L^1$ and $L^\infty$ to reach the exact exponent. Appendices~\ref{sec:sharp} and~\ref{sec:lattices} give the proofs. The same explicit formula extends beyond lattices to Schatten classes and infinite-dimensional noncommutative $L^a$ spaces by Corollary~\ref{cor:nc}.

\begin{center}
\small
\renewcommand{\arraystretch}{1.12}
\begin{tabular}{@{}lccc@{}}
\toprule
$X$ & $q_{\mc}(X)$ & $\mathcal P(X)=\mathcal W(X)$ & A.e.\ convergence for every $f$\\
\midrule
$L^{4/3}[0,1]$ & $2$ & $[4,\infty)$ & Yes\\
$L^2[0,1]$ & $2$ & $[2,\infty)$ & Yes\\
$L^4[0,1]$ & $4$ & $[4,\infty)$ & Yes\\
\bottomrule
\end{tabular}
\end{center}
The two dual spaces $L^{4/3}$ and $L^4$ have the same packing exponents and different martingale cotypes. The difference $q_{\pack}(L^a)-q_{\mc}(L^a)$ becomes arbitrarily large as $a\downarrow1$.

\subsection{The same exponents and opposite convergence behaviour}
\begin{theorem}[Same exponents, opposite convergence]\label{thm:spectra}
For each $2\leq b<\infty$ there are two complex Banach lattices $Y_b$ and $Q_b$, the first UMD and the second failing UMD, such that
\begin{equation}\label{eq:spectra}
 \mathcal P(Y_b)=\mathcal W(Y_b)=\mathcal P(Q_b)=\mathcal W(Q_b)=(b,\infty).
\end{equation}
For $b>2$ there also exist such pairs with both exponent sets equal to $[b,\infty)$. For $b=2$ the closed case forces Hilbert space up to isomorphism.
\end{theorem}

The construction puts finite-dimensional blocks into an $\ell^2$ sum. Qiu's iterated mixed norms \cite{Qiu} allow the UMD constants of one family of blocks to grow without bound. The other family has uniformly bounded UMD constants. The two families contain the same large $\ell^t$ subspaces that obstruct smaller exponents, and their lattice estimates give the same upper bounds. Appendix~\ref{sec:lattices} supplies the construction.

Recall that Fourier type $r$ means boundedness of the Fourier coefficient map from $L^r(\T;X)$ to $\ell^{r'}(\Z;X)$.

\begin{corollary}[A non-UMD lattice with every exponent above two]\label{cor:near}
There is a superreflexive Banach lattice $Q_2$ with both packet estimates for every $q>2$ and Fourier type $r$ for every $1<r<2$ for which \eqref{eq:two_limits} holds for a generic $f$ in every $L^p(\T;Q_2)$, $1<p<\infty$.
\end{corollary}
\begin{proof}
Take $b=2$ in Theorem~\ref{thm:spectra}. Theorem~\ref{thm:packing} gives superreflexivity, \eqref{eq:alllat} gives the Fourier type assertion, and Theorem~\ref{cor:divergence} gives both limits.
\end{proof}

\subsection{Back to the Kalton--Peck space}
There is a direct reason why the Fourier series of $Z_2$-valued functions converge. As recalled and proved quantitatively in Appendix~\ref{sec:kp}, $Z_2$ is isomorphic to a quotient of a subspace of an intermediate UMD space \cite{SS}. The maximal inequality of Hyt\"onen and Lacey passes to the subspace by restriction. For the quotient, lift each value of a simple function to a vector of at most twice its quotient norm. Partial sums commute with the quotient map, so the same inequality holds up to a factor of two. Density gives the estimate for all $f$. This proof is independent of the nonrepresentation claim.

Thus $Z_2$ and Hilbert space have the same almost-everywhere convergence property. How close are their packing estimates?

Write $\Pi_X(\lambda)$ for the largest possible ratio of total tile length to $|F|$ in \eqref{eq:sp}, understood as a supremum over $0<|F|<\infty$. For $Z_2$ we obtain
\[
 \boxed{\qquad \Pi_{Z_2}(\lambda)\asymp
 \lambda^{-2}\log^2(1/\lambda)\qquad(\lambda\downarrow0).\qquad}
\]
The logarithm is visible in a single calculation. In Kalton--Peck coordinates \cite{KP}, the norm is equivalent to
\[
 \rho(x,y)=\norm x_2+\norm{y-\Omega(x)}_2,\qquad
 \Omega(x)_j=x_j\log\frac{\norm x_2}{|x_j|},
\]
with zero at zero coordinates. Assign the values $(e_j,0)$ to $N$ equal intervals. Each row of the normalized discrete Fourier average has first coordinate $x$ with $|x_j|=1/N$. Consequently
\[
 \Omega(x)=\tfrac12(\log N)x,\qquad
 \rho(x,0)=\frac{1+\frac12\log N}{\sqrt N}.
\]
The continuous coefficients at the $N$ centered frequencies differ only by a factor of modulus between $2/\pi$ and one. Lemma~\ref{lem:onetile} therefore gives $N$ large tiles at height comparable to $(1+\log N)/\sqrt N$. The matching upper bound and the transition in finite dimensions are proved in Appendix~\ref{sec:kp}. The same logarithmic loss occurs on an intermediate UMD lattice.

\subsection{What is left to determine}
Theorems~\ref{thm:qual} and~\ref{thm:packing} identify the two qualitative classes. The quantitative question left open here concerns the best packing exponent in a general superreflexive space. Is it always
\[
 \max\{q_{\mc}(X),p_{\typ}(X)'\}?
\]
This is a lower bound for every $X$. It is the answer on Banach lattices and on the Kalton--Peck space. Appendix~\ref{sec:cost} gives a second formulation involving a local interpolation upper bound. Whichever value the exponent takes, Theorem~\ref{thm:spectra} shows why sharp counting alone cannot decide whether the Fourier series of every function converges almost everywhere.

\appendix
\section{Comparing frequency annuli with martingale differences}\label{sec:scale}
This appendix proves the two facts used in Lemma~\ref{cor:scale}.

Let $E_k$ average on the standard half-open dyadic intervals of length $2^{-k}$ on $\R$, and put $D_k=E_{k+1}-E_k$. Let $(\Delta_j)_{j\in\Z}$ be a smooth homogeneous Fourier resolution of the identity, with multipliers supported in $\{2^{j-1}\leq |\xi|\leq2^{j+1}\}$, obtained from a smooth low-pass cutoff. Choose companion annular multipliers $\widetilde\Delta_j$ identically one on the support of $\Delta_j$, with fixed slightly enlarged annuli. Constants below may depend on these fixed cutoffs.

\begin{lemma}[Scale comparison]\label{lem:scale}
For every Banach space $X$, $1<s<\infty$ and $f\in L^s(\R;X)$,
\begin{equation}\label{eq:scale}
 \left(\sum_j\norm{\Delta_jf}_s^s\right)^{1/s}
 \asymp_s
 \left(\sum_k\norm{D_kf}_s^s\right)^{1/s},
\end{equation}
with both sides allowed to be infinite and constants independent of $X$.
\end{lemma}
Lemma~\ref{lem:scale} is a homogeneous, Banach-valued version of the Haar description of the Besov seminorm $\dot B^0_{s,s}$. For the scalar Haar theory and further references see \cite{GSU}. We give the kernel proof to keep the constants independent of the coefficient space. The resulting diagonal annular estimate is the discrete counterpart of the one-sided Littlewood--Paley--Stein inequalities studied by Mart\'inez, Torrea and Xu \cite{MTX}.
\begin{proof}
For a fixed annular convolution $A_j=\Delta_j$ or $\widetilde\Delta_j$, we claim that
\begin{equation}\label{eq:almostdiag}
 \norm{D_kA_j}_{s\to s}+\norm{A_jD_k}_{s\to s}
 \leq C_s2^{-c_s|j-k|},\qquad c_s>0.
\end{equation}
The low-frequency case $j\leq k$ follows from the interval Poincar\'e inequality $\norm{D_kg}_s\lesssim 2^{-k}\norm{g'}_s$ and the $L^1$ derivative-kernel estimate for $A_j$. In the opposite ordering, let $K_j$ be the mean-zero convolution kernel of $A_j$. The kernel of $E_k A_j$ is
\[
 L(x,y)=|I|^{-1}\int_I K_j(z-y)\,dz,\qquad x\in I,\ |I|=2^{-k}.
\]
The antiderivative of $K_j$ has $L^1$ norm $O(2^{-j})$, so $\sup_x\int |L(x,y)|\,dy\lesssim2^{k-j}$. On the other hand, $\sup_y\int|L(x,y)|\,dx\lesssim1$, by the $L^1$ kernel bound and the interval partition. The positive-kernel estimate on scalar $L^s$, applied to $\norm f_X$, gives a factor $2^{-(j-k)(1-1/s)}$. Subtract adjacent expectations to treat $D_k$. Transposing the scalar kernels and interchanging $s,s'$ gives the bounds in the reversed operator order. This proves \eqref{eq:almostdiag}. Only norming by finite-tensor dual functions is needed, so no Radon--Nikod\'ym assumption on $X^*$ enters.

The expansions $f=\sum_kD_kf=\sum_j\widetilde\Delta_j\Delta_j f$ converge in $L^s$ when summed over increasing finite scale ranges. For the first expansion use contractivity of the expectations, convergence of fine averages, and convergence of coarse averages to zero (first for compactly supported functions, then by density). For the second use the telescoping low-pass resolution and its approximate identity properties. The restriction $s>1$ ensures convergence of the coarse smooth averages to zero. Applying \eqref{eq:almostdiag} to either expansion and using discrete Young's inequality on $\ell^s(\Z)$ proves both bounds in \eqref{eq:scale}. For infinite scale norms one first truncates the input expansions and passes to the limit on finite sets of output indices.
\end{proof}

\begin{lemma}[Dyadic reduction at a fixed exponent]\label{lem:dyadic}
Let $s\geq2$. If every finite dyadic martingale $M$ with constant initial value satisfies $\sum_{j=1}^n\E\norm{M_j-M_{j-1}}^s\leq C^s\E\norm{M_n}^s$, then $X$ has martingale cotype $s$.
\end{lemma}
\begin{proof}
Here is the renorming argument of Pisier \cite{Pisier75,Pisier}. Take $\delta>0$ with $\delta C^s\leq1/2$ and set
\[
 \Phi(x)=\inf_{M_0=x}
 \left(\E\norm{M_n}^s-\delta\sum_{j=1}^n\E\norm{M_j-M_{j-1}}^s\right),
\]
using all finite binary martingales with equiprobable branches, including constant ones. Thus $\frac12\norm x^s\leq\Phi(x)\leq\norm x^s$. Extending the shorter martingale by constant steps and grafting two near minimizers under the first split gives
\[
 \Phi((x+y)/2)+\delta\norm{(x-y)/2}^s\leq(\Phi(x)+\Phi(y))/2 .
\]
Local boundedness and midpoint convexity give continuity and convexity. For a finitely supported random vector $Z$, average this inequality over two independent copies. Jensen's inequality in the midpoint term and in one copy of the difference yields
\[
 \Phi(\E Z)+2^{-s}\delta\,\E\norm{Z-\E Z}^s\leq\E\Phi(Z).
\]
Apply this on each atom of the preceding finite sigma field and telescope. To pass to general finite martingales, choose increasing finite subfields $\mathcal G_j\subset\mathcal F_j$ successively so that $M_j$ is approximated in $L^s$ by a $\mathcal G_j$-simple function to within $\varepsilon$. Then $\E(M_n\mid\mathcal G_j)=\E(M_j\mid\mathcal G_j)$ differs from $M_j$ by at most $2\varepsilon$ in $L^s$. Let $\varepsilon$ decrease to zero.
\end{proof}

\section{The Hilbert space endpoint and interpolation}\label{sec:sharp}
Write $p_{\FT}(X)$ for the supremum of $1\le p\le2$ for which the Fourier coefficient map $L^p(\T;X)\to\ell^{p'}(\Z;X)$ is bounded.

\subsection{Fourier coefficients as a finite matrix}
\begin{lemma}[A finite matrix test]\label{lem:matrix}
Let $2\leq q<\infty$ and assume any one of the weak coefficient estimate \eqref{eq:localcoeffweak}, Fourier type $q'$, or $(W_q)$. For every $N=2^m$ there is a scalar $N\times N$ matrix $U$ with $|U_{kj}|=1$ such that
\begin{equation}\label{eq:matrix}
 \frac1N\sum_{k=1}^{N}\left\|\sum_{j=1}^{N}U_{kj}x_j\right\|
 \leq K N^{1/q'}\max_j\norm{x_j},\qquad x_j\in X ,
\end{equation}
with $K$ independent of $N$. This estimate implies that both $X$ and $X^*$ have Rademacher type $r$ for every $1\leq r<q'$. When $q=2$ both have type two.
\end{lemma}
\begin{proof}
Fourier type $q'$ gives \eqref{eq:localcoeffweak} by inclusion and Chebyshev. Under the weak estimate, rearranging and summing the first $N$ terms gives
\[
 \sum_{k\in A}\norm{\widehat g(k)}\lesssim N^{1-1/q}\norm g_\infty
 \quad (|A|=N).
\]
Let $g=x_j$ on $[(j-1)/N,j/N)$ and take centered residue representatives $-N/2\leq k<N/2$. Then
\[
 \widehat g(k)=\frac{\operatorname{sinc}(\pi k/N)}{N}
 \sum_{j=1}^{N}e^{-2\pi i k(j-1/2)/N}x_j ,
 \qquad \operatorname{sinc}(t)=\frac{\sin t}{t},\quad \operatorname{sinc}(0)=1.
\]
The sinc factor is at least $2/\pi$, proving \eqref{eq:matrix}. In the Walsh case use the same step function and the $N$ tiles $[0,1)\times[k,k+1)$, $0\leq k<N$. The first $N$ Walsh functions give a sign matrix on the $N$ subintervals. H\"older's inequality and \eqref{eq:W} give \eqref{eq:matrix} for this matrix.

Regard \eqref{eq:matrix} as an estimate from $\ell^\infty_N(X)$ to $\ell^1_N(X)$. Finite-sum duality gives the identical estimate on $X^*$ for the transposed matrix. For $Y=X$ or $X^*$, replace $x_j$ by $z_j y_j$, with independent uniform phases $z_j$. The summands indexed by rows have the same law. Taking expectations gives
\[
 \E\left\|\sum_{j=1}^N z_j y_j\right\|\leq K N^{1/q'}\max_j\norm{y_j}.
\]
Padding by zeros gives this for every $N$ up to an absolute factor. Conditioning on the signs of $\operatorname{Re}z_j$ gives Rademacher signs multiplied by $2/\pi$. Jensen and the Kahane--Khintchine inequality \cite{HNVW} therefore yield
\begin{equation}\label{eq:equaltype}
 \left(\E\left\|\sum_{j=1}^N\varepsilon_j y_j\right\|^2\right)^{1/2}
 \lesssim K N^{1/q'}\max_j\norm{y_j}.
\end{equation}
If $\sum_j\norm{y_j}^r=1$ and $r<q'$, the block $2^{-d-1}<\norm{y_j}\leq2^{-d}$ has at most $2^{(d+1)r}$ terms. Sum \eqref{eq:equaltype} over $d\geq0$ by Minkowski. The geometric series converges.

At $q=2$ we use the classical implication from equal-norm type two to type two, attributed to Pisier in the discussion of James's work in \cite[Section 2]{HH}. We include the repetition proof. For arbitrary nonzero $y_j$, repeat $v_j=y_j/\norm{y_j}$ exactly $m_j=\lceil M\norm{y_j}^2\rceil$ times. The resulting random coefficient of $v_j$ is a sum of $m_j$ independent signs. It has the law of $\varepsilon_j A_j$ with $A_j\geq0$ independent of the signs, $\E A_j\gtrsim\sqrt{m_j}$ by scalar Khintchine, and the groups independent. Conditional Jensen and the contraction principle for signs give
\[
 \sqrt M\left(\E\left\|\sum_j\varepsilon_j y_j\right\|^2\right)^{1/2}
 \lesssim\left(\E\left\|\sum_j\varepsilon_j A_jv_j\right\|^2\right)^{1/2}
 \lesssim K\Big(\sum_j m_j\Big)^{1/2}.
\]
The last step is \eqref{eq:equaltype}. Divide by $\sqrt M$ and let $M\to\infty$. This proves type two on both spaces.
\end{proof}

\begin{proposition}[Universal lower bounds]\label{prop:typeobst}
For every $X$,
\begin{align}
 \min\{q_{\pack}(X),q_W(X)\}&\geq\max\{q_{\mc}(X),p_{\typ}(X)'\}, \label{eq:lowernew}\\
 p_{\FT}(X)'&\geq\max\{q_{\ct}(X),p_{\typ}(X)'\}.\label{eq:ftbound}
\end{align}
If $X$ contains $\ell_N^a$ uniformly, $1\leq a<\infty$, all three indices on the left are at least $\max(a,a')$.
\end{proposition}
\begin{proof}
The type assertions follow from Lemmas~\ref{lem:onetile} and~\ref{lem:matrix}. Type $r$ on the dual implies cotype $r'$ on $X$. Pair two Rademacher sums, use Cauchy--Schwarz and take the supremum over dual sequences in the unit ball of $\ell^r(X^*)$. Martingale cotype implies Rademacher cotype by testing independent signs. The martingale bounds come from Propositions~\ref{prop:nec} and~\ref{prop:walsh}.

For a direct finite-dimensional test of \eqref{eq:matrix}, take $x_j=e_j$ in $\ell_N^a$. The left side is $N^{1/a}$, forcing $q\geq a'$. For the Fourier and Walsh matrices above, take instead $x_j=N^{-1/a}(\overline{U_{kj}})_{k=1}^N$. Orthogonality of rows gives $N^{1-1/a}$ on the left, forcing $q\geq a$. Uniform embeddings cost only their distortion.
\end{proof}

\subsection{Interpolation for individual packets}
\begin{lemma}[Bounded-coefficient synthesis in Hilbert space]\label{lem:hsynthesis}
Let $\calU$ be strongly disjoint, and let scalar functions $\psi_u$ have Fourier support in $-\omega_u$ and satisfy
\[
 |\psi_u(x)|\leq C\langle(x-c(I_u))/l_u\rangle^{-100}.
\]
Write $L_{\calU}=\sum_u l_u$. For any Hilbert space $H$ and $h_u\in H$ with $\norm{h_u}_H\leq1$,
\begin{equation}\label{eq:hsyn}
 \left\|\sum_{u\in\calU}\psi_u h_u\right\|_{L^2(\R;H)}
 \lesssim L_{\calU}^{1/2}.
\end{equation}
The constant depends only on the common decay bound.
\end{lemma}
\begin{proof}
In the expanded Hilbert square only frequency-intersecting pairs contribute. For $l_v\leq l_u$ the decay of the packets gives
\[
 |\langle\psi_u,\psi_v\rangle_{L^2}|\lesssim
 l_v\langle(c(I_v)-c(I_u))/l_u\rangle^{-20}.
\]
For instance, the triangle inequality for scaled distances bounds the product of weights by the displayed decay times an integrable weight at scale $l_v$. Fix $u$. If $v,w$ both have length at most $l_u$ and their frequency intervals meet $\omega_u$, then, writing $l_w\leq l_v$,
\[
 |\xi_v-\xi_w|\leq (2l_v)^{-1}+(2l_w)^{-1}+l_u^{-1}\leq 2l_w^{-1}.
\]
Thus their spatial intervals are pairwise disjoint, by strong disjointness (this includes the diagonal term $v=u$ when it occurs). Since $l_v\leq l_u$, the weight at $c(I_v)$ is comparable to that on $I_v$. Consequently the sum of the displayed inner product bounds over these $v$ is bounded by
\[
 C\int_\R\langle(x-c(I_u))/l_u\rangle^{-20}\,dx\lesssim l_u.
\]
Sum in $u$ and use $|\langle h_u,h_v\rangle_H|\leq1$, counting pairs in the two length orders. This gives \eqref{eq:hsyn}. The bound uses only uniformly bounded coefficients. A full weighted Bessel inequality would be a stronger assertion.
\end{proof}

\begin{proposition}[Interpolation bound]\label{prop:interpPack}
Let $B$ be a Banach space, $H$ Hilbert and $(B,H)$ a compatible couple. For $0<\theta<1$, the space $E=[B,H]_\theta$ satisfies $\SP_{2/\theta}$, without a UMD assumption on $B$. Hilbert spaces satisfy $\SP_2$. These estimates also pass to subspaces and quotients with the usual norm-equivalence losses.
\end{proposition}
\begin{proof}
For every $\lambda$-heavy tile select witnesses $\zeta_u,m_u,x_u$ giving $\norm{\zeta_u(x_u)T_{m_u}f(x_u)}\geq\lambda/2$. Put
\[
 \psi_u(y)=l_u\zeta_u(x_u)K_{m_u}(x_u-y).
\]
The support and decay assumptions of Lemma~\ref{lem:hsynthesis} hold uniformly. To check the decay, multiply the decay of $\zeta_u(x_u)$ about $c(I_u)$ by the kernel estimate \eqref{eq:kernel} about $x_u$. The resulting product is bounded by a constant times $\langle(y-c(I_u))/l_u\rangle^{-100}$. Define the same scalar analysis operator on every coefficient space,
\[
 Af=\big(l_u^{-1}\int_\R\psi_u(y)f(y)\,dy\big)_{u\in\calU}.
\]
Its output norm is the weighted $\ell^1$ norm $\sum_u l_u\norm{(Af)_u}$. At the Banach endpoint, integration of the decay gives
\[
 \norm{A}_{L^\infty(B)\to\ell^1(l;B)}\lesssim L_{\calU}.
\]
At the Hilbert endpoint, dual testing against vectors of norm at most one and \eqref{eq:hsyn} give
\[
 \norm{A}_{L^2(H)\to\ell^1(l;H)}\lesssim L_{\calU}^{1/2}.
\]
(The complex pairing uses conjugate kernels if necessary, which preserves the same estimate.) Complex interpolation and the finite weighted $\ell^1$ interpolation identity \cite{BL} give
\begin{equation}\label{eq:interpA}
 \norm{Af}_{\ell^1(l;E)}\lesssim
 L_{\calU}^{1-\theta/2}\norm f_{L^{2/\theta}(E)}.
\end{equation}
The required embedding of the Bochner input into the interpolated input can also be seen directly on simple functions. Normalize $\norm f_{2/\theta}=1$, write $f=\sum_i\one_{F_i}a_i v_i$ with disjoint sets, $a_i>0$, $\norm{v_i}_E=1$, and take strip lifts $V_i(z)$ of the $v_i$ with boundary budgets at most $1+\varepsilon$. The function $\sum_i\one_{F_i}a_i^{z/\theta}V_i(z)$ has the correct $L^\infty(B)$ and $L^2(H)$ boundary budgets, since $\sum_i |F_i|a_i^{2/\theta}=1$. Density gives \eqref{eq:interpA}. For $\theta=1$ use the Hilbert estimate directly.

By the witnesses and $\norm f_E\leq\one_F$, the left side of \eqref{eq:interpA} is at least $\lambda L_{\calU}/2$, and the right side is bounded by $CL_{\calU}^{1-\theta/2}|F|^{\theta/2}$. Rearranging gives $\SP_{2/\theta}$. The subspace assertion is immediate. For a quotient, lift simple coefficient functions with norm at most twice their quotient norm, keeping the same support. Scalar multipliers commute with the quotient map. General bounded functions supported in $F$ of finite measure follow by approximation by bounded simple functions in a finite $L^p$, because each of finitely many selected kernel evaluations converges by H\"older's inequality. The same argument works for the Hilbert case and for equivalent norms.
\end{proof}

\begin{corollary}[Common interpolation bound]\label{cor:interp}
For $E=[B,H]_\theta$ as in Proposition~\ref{prop:interpPack}, and $q=2/\theta$, all three estimates $\SP_q$, $(W_q)$ and Fourier type $q'$ hold. The same conclusion holds at $\theta=1$ with $E=H$.
\end{corollary}
\begin{proof}
The Walsh argument is the dyadic version of \cite[Proposition 3.8]{AU}. The Fourier type assertion uses classical Hausdorff--Young interpolation \cite{Peetre,BL}. For each finite disjoint Walsh family consider the linear map
\[
 f\longmapsto (|I_Q|^{-1/2}\langle f,w_Q\rangle)_{Q\in\mathcal A},
 \qquad \mu(\{Q\})=|I_Q|.
\]
It is contractive from $L^\infty(B)$ to $L^\infty(\mu;B)$ by the packet modulus. It is contractive from $L^2(H)$ to $L^2(\mu;H)$ by orthogonality. Indeed, if $J\subset I$ with $|I|=2^d|J|$, the packet of index $n$ on $I$ restricts to a scalar multiple of the character of index $\lfloor n/2^d\rfloor$ on $J$, by the binary definition of Walsh functions. The frequency interval of this character contains that of the original tile. Disjointness forces the tile over $J$ to use a different character. Interpolation yields \eqref{eq:W} with constant one. For Fourier type interpolate finite coefficient maps from $L^1(B)$ to $\ell^\infty(B)$ and from $L^2(H)$ to $\ell^2(H)$, then exhaust the integers.
\end{proof}

\begin{remark}[Earlier interpolation arguments]
The use of a Hilbert endpoint and the exponent $2/\theta$ in tile estimates goes back to Hyt\"onen and Lacey. For Fourier tile-type see \cite[Lemma 7.1 and Proposition 7.3]{HL}, including the simple-function strip lift used in the proof of Proposition~\ref{prop:interpPack}. For Walsh tile-type see \cite[Proposition 3.1]{HLW} and \cite[Proposition 4.5]{HLP}. These tree estimates use a UMD left endpoint. The $L^a$ consequence stated in \cite[Proposition 3.1]{HLW} covers $q>\max(a,a')$, including noncommutative $L^a$. Amenta and Uraltsev \cite[Proposition 3.8]{AU} already use an arbitrary Banach endpoint for disjoint packets in the triadic Walsh model.

For the continuous Fourier sizes \eqref{eq:size} we froze one evaluation per tile and interpolated into weighted $\ell^1$. The Hilbert space argument only requires almost orthogonality for bounded coefficients. The other endpoint is then available for every Banach space, in particular $L^1$ and $L^\infty$. This is what gives attainment for individual tiles. We make no endpoint assertion here for the tree estimates.
\end{remark}

\begin{proof}[Proof of Theorem~\ref{thm:hilbintro}]
The Hilbert space estimates follow from Corollary~\ref{cor:interp} and pass to isomorphic copies. Lemma~\ref{lem:onetile} gives (2)$\Rightarrow$(3). Either (3) or (4) gives type two on $X$ and $X^*$ by Lemma~\ref{lem:matrix}. Hence $X$ has type and cotype two, so Kwapie\'n's theorem \cite{Kwapien} applies. The argument for (3) uses only the first absolute moment of the discrete Fourier transform in \eqref{eq:matrix}.
\end{proof}

\section{The lattice formula and the two examples}\label{sec:lattices}
For a lattice $X$, $p$-convexity and $q$-concavity mean, respectively, that for all finite families
\[
 \left\|\Big(\sum_j |x_j|^p\Big)^{1/p}\right\|
 \leq C_p\Big(\sum_j\norm{x_j}^p\Big)^{1/p},
 \qquad
 \Big(\sum_j\norm{x_j}^q\Big)^{1/q}
 \leq C_q\left\|\Big(\sum_j |x_j|^q\Big)^{1/q}\right\|.
\]
The expressions inside the norms use the lattice functional calculus.

\begin{proposition}[Lattice upper bound]\label{prop:lat}
If $2<q<\infty$ and $X$ is $q'$-convex and $q$-concave, then $X$ satisfies $\SP_q$, $(W_q)$ and Fourier type $q'$.
\end{proposition}
\begin{proof}
The simultaneous renorming of Figiel and Johnson \cite[Proposition 1.d.8]{LT} makes both lattice constants one. Pisier's interpolation theorem \cite[Section 2.8 and Theorem 2.11]{PisierLat} then represents the renormed lattice as $[B,H]_\theta$ with $H$ Hilbert and
\[
 \frac{1}{q'}=1-\theta+\frac{\theta}{2},
 \qquad\text{hence}\qquad \theta=\frac{2}{q}.
\]
Apply Corollary~\ref{cor:interp} and return to the original norm.
\end{proof}

\begin{proof}[Proof of Theorem~\ref{thm:latticeintro}]
Set $d=\max\{q_{\ct}(X),p_{\typ}(X)'\}$. Proposition~\ref{prop:typeobst} gives
\[
 \min\{q_{\pack}(X),q_W(X),p_{\FT}(X)'\}\geq d,
\]
since $q_{\mc}\geq q_{\ct}$. This settles the infinite case. For every finite $q>d$ choose a type exponent $r>q'$ and a cotype exponent $s<q$ of $X$. A Banach lattice with type $r$ is $p$-convex for each $p<r$, and cotype $s$ gives $t$-concavity for each $t>s$ \cite[Proposition 2.5.3]{LoristThesis}, following \cite[Section 1.f]{LT}. Thus Proposition~\ref{prop:lat} applies at $q$. Taking infima and using \eqref{eq:lowernew} once more gives
\begin{equation}\label{eq:alllat}
 q_{\pack}(X)=q_W(X)=p_{\FT}(X)'=d
 =\max\{q_{\mc}(X),p_{\typ}(X)'\}.
\end{equation}
The strict inequalities in this step matter. They give equality of indices without a general assertion of attainment.

For $X=L^a[0,1]$, disjoint indicators normalized in $L^a$ give the lower bound $\max(a,a')$ in Proposition~\ref{prop:typeobst}. When $a<2$ use $L^a=[L^1,L^2]_{2/a'}$, and when $a>2$ use $L^a=[L^\infty,L^2]_{2/a}$. Corollary~\ref{cor:interp} gives both endpoints, including constant one for $(W_q)$. The case $a=2$ follows by orthogonality and Proposition~\ref{prop:interpPack}. Power-type uniform convexity of $L^a$ and Pisier's theorem \cite{Pisier75,Pisier} give martingale cotype $\max(2,a)$, which is sharp by the independent-sign test on disjoint unit vectors when $a>2$.
\end{proof}

\subsection{Constructing the pair with identical exponents}
\begin{proof}[Proof of Theorem~\ref{thm:spectra}]
\pstep{The blocks}We use Qiu's finite mixed-norm spaces \cite[Theorem 3.10 and Section 5]{Qiu}. On the two-point probability space $D$ define
\[
 E_0(t)=\mathbb C,\qquad E_{m+1}(t)=L^2(D;L^t(D;E_m(t))),\qquad t>2.
\]
There are three facts about these spaces. First, the UMD constants at exponent two are unbounded in $m$ for each fixed $t>2$, by Qiu's result applied to the real subspaces. Second, by using only the $m$ coordinates with exponent $t$, one obtains an isometric copy of $\ell^t_{2^m}$ after normalization. Third, $E_m(t)$ is $2$-convex and $t$-concave with constants one independently of $m$. Indeed, Minkowski's inequality preserves $p$-convexity and $q$-concavity with constants one under an outer $L^u$ norm when $p\leq u\leq q$. The same observation applies to outer $\ell^2$ sums in this range.

\pstep{The closed case}For $b>2$, the pair $\ell^b$ and $(\bigoplus_{m\geq1} E_m(b))_{\ell^2}$ realizes the closed case. The second space contains the finite blocks with unbounded UMD constants. Both spaces have $q'$-convexity and $q$-concavity for $q\geq b$, giving both estimates by Proposition~\ref{prop:lat}. Both contain arbitrarily large $\ell^b$ blocks, which exclude $q<b$.

\pstep{The open case}For the open case put $t_n=b+1/n$. Choose integers $m_n$ so large that, writing $D_n=2^{m_n}$,
\[
 \beta_2(E_{m_n}(t_n))\geq n,\qquad
 D_n^{1/b-1/t_n}\geq n .
\]
Here $\beta_2$ is the martingale transform constant at exponent two. Such choices are possible for each $n$ separately. Define
\[
 Y_b=\Big(\bigoplus_{n\geq1}\ell^{t_n}_{D_n}\Big)_{\ell^2},
 \qquad
 Q_b=\Big(\bigoplus_{n\geq1}E_{m_n}(t_n)\Big)_{\ell^2}.
\]
The second space fails UMD by restriction to its blocks. To check that $Y_b$ is UMD, fix $u>b+1$. The spaces $\ell^{t_n}_{D_n}$ interpolate between $\ell^2_{D_n}$ and $\ell^u_{D_n}$. Their martingale transforms on Bochner $L^2$ have a uniform bound by interpolation, since $\ell^u$ is UMD. Here one interpolates the linear operators $\sum_j\varepsilon_j(\E_j-\E_{j-1})$ on the full terminal $L^2$ spaces. Squaring and summing over $n$ gives UMD for $Y_b$.

\pstep{The exponent sets in the open case}For $q>b$, discard finitely many initial blocks so that $2<t_n\leq q$ thereafter. Each tail is $q'$-convex and $q$-concave with constants one by Minkowski. The finite head is lattice isomorphic to Euclidean space, so an equivalent lattice norm gives the same inequalities on the full sum. Proposition~\ref{prop:lat} applies. Finally, each space contains $\ell^{t_n}_{D_n}$ isometrically. The conjugate-row test in Proposition~\ref{prop:typeobst}, at size $D_n$, would give for either estimate at any $q\leq b$
\[
 n\leq D_n^{1/b-1/t_n}\leq D_n^{1/q-1/t_n}\leq K_q
\]
with a constant independent of $n$. This is impossible. The endpoint assertion at $b=2$ follows from the equivalences already proved in Theorem~\ref{thm:hilbintro}.
\end{proof}

\section{Local interpolation bounds and Schatten classes}\label{sec:cost}
We make the dependence on equivalent norms explicit. For $0<\theta<1$ let
\[
 D_\theta(X)=\inf_T \norm T\,\norm{T^{-1}},
 \qquad T:X\xrightarrow{\ \sim\ } M/N,\qquad
 N\subset M\subset [B,H]_\theta ,
\]
where $M,N$ are closed subspaces, $B$ is any Banach space, $H$ is Hilbert and the interpolation norm is the standard complex method norm. Take the infimum over all such couples and isomorphisms, with value $\infty$ if none exist. Write $D_\theta^{\UMD}$ when $B$ is required to be UMD. Define
\[
 \theta_*(X)=\sup\big(\{0\}\cup\{\theta\in(0,1):D_\theta(X)<\infty\}\big).
\]

Here the ambient space uses a single couple. An \emph{intermediate UMD} space is itself isomorphic to $[B,H]_\theta$ with $B$ UMD, with no subspace or quotient operation.

We also use Pisier's local class \cite[Sections 5--7]{PisierHilb}. A finite-dimensional normed space is $\theta$-Euclidean if it is isometric to the space at zero of a compatible complex interpolation family on the disk whose boundary norms are Hilbert norms on a set of normalized measure at least $\theta$. Let $D_\theta^\loc(X)$ denote the same infimum of distortions with the ambient space now an ultraproduct of $\theta$-Euclidean spaces. Set
\[
 \theta_*^\loc(X)=\sup\big(\{0\}\cup\{\theta\in(0,1):D_\theta^\loc(X)<\infty\}\big).
\]
We make no claim that the two indices differ.

With $\calU,f,F$ as in \eqref{eq:sp} and $0<|F|<\infty$, put
\[
 \Pi_X(\lambda)=\sup_{\calU,f,F}\frac{\sum_{u\in\calU}l_u}{|F|},
 \qquad P_q(X)=\sup_{\lambda>0}\lambda\,\Pi_X(\lambda)^{1/q}.
\]
Thus $P_q^q$ is the best constant in \eqref{eq:sp}. Let $W_q(X)$ be the optimal $C$ in \eqref{eq:W} and $F_q(X)$ the norm of the Fourier coefficient map $L^{q'}(\T;X)\to\ell^q(\Z;X)$.

\begin{proposition}[Quantitative interpolation bounds]\label{prop:two}
For $q=2/\theta>2$,
\begin{equation}\label{eq:distupper}
 \max\{P_q(X),W_q(X),F_q(X)\}\leq C D_\theta^\loc(X)\leq C D_\theta(X)
 \leq C D_\theta^{\UMD}(X),
\end{equation}
with $C$ independent of $\theta$ and $X$. In particular,
\begin{equation}\label{eq:twosided}
 \max\{q_{\mc}(X),p_{\typ}(X)'\}
 \leq q_{\pack}(X)\leq 2/\theta_*^\loc(X)
\end{equation}
with $2/0=\infty$. The same bounds hold for $q_W$. Both ends in \eqref{eq:twosided} agree on every Banach lattice.
\end{proposition}
\begin{proof}
\pstep{Step 1: local and global distortion}First, $D_\theta^\loc\leq D_\theta$. Indeed, by \cite[Theorem 6.8 and Remark 7.2]{PisierHilb}, $D_\theta^\loc(X)$ is the least bound for the norms of $T\otimes I_X$ on $\ell^2_n(X)$ for all $n$ and all scalar matrices of norm at most one in
\[
 [B_{\rm reg}(\ell^2_n),B(\ell^2_n)]_\theta .
\]
The regular norm is the operator norm of the entrywise absolute value. For $[B,H]_\theta$ the bound is one by bilinear interpolation of matrix action. At the first endpoint use entrywise domination, and at the second use Hilbert space. The bound passes to subspaces and quotients by lifting each input vector separately, and an isomorphism costs its distortion. The matrix formula also makes locality explicit.

\pstep{Step 2: interpolation on a $\theta$-Euclidean space}We prove the analytic estimates first on a $\theta$-Euclidean space $E$. Choose a measurable Hilbert part $\Gamma$ of measure exactly $\theta$. For the frozen operator in \eqref{eq:interpA}, the finite Walsh analysis map and a finite Fourier coefficient map, the endpoint input and output exponents and bounds from Appendix~\ref{sec:sharp} are
\[
\begin{array}{c|cc|cc}
 & (p_0,r_0)& M_0 &(p_1,r_1)&M_1\\ \hline
 A&(\infty,1)&C L_{\calU}&(2,1)&C L_{\calU}^{1/2}\\
 \text{Walsh}&(\infty,\infty)&1&(2,2)&1\\
 \text{Fourier}&(1,\infty)&1&(2,2)&1 .
\end{array}
\]
Here 1 indexes $\Gamma$, and 0 its complement. For each row write $1/p=(1-\theta)/p_0+\theta/p_1$ and likewise for $r$. We give the interpolation detail to retain uniform constants.

Use simple unit inputs $\sum_i\one_{A_i}a_i v_i$ on disjoint sets, with $a_i>0$ and unit $v_i\in E$. By the family norm and duality formulas \cite[Section 5.2]{PisierHilb}, unit vectors of $E$ and $E^*$ have analytic lifts to their respective families with boundary budgets $1+\varepsilon$. Let $w$ be analytic with real part the Poisson extension of $\one_\Gamma$ and $w(0)=\theta$. Multiply the lift of $v_i$ by
\[
 a_i^{\,p((1-w)/p_0+w/p_1)}.
\]
The input at zero is unchanged and the $L^{p_j}$ boundary norms are at most $1+\varepsilon$ on part $j$. Lift a unit vector of the weighted output dual similarly with $r',r_0',r_1'$ and the dual family. When $r=1$ simply lift each dual coordinate with budget $1+\varepsilon$, since both dual endpoint exponents are infinite. Pair the output of the first lift with the second, using the fixed weights and bilinear duality. The scalar function lies in the Smirnov class since the sums are finite and the extra scalar factors are bounded. The logarithmic mean inequality at zero gives the bound $(1+\varepsilon)^2 M_0^{1-\theta}M_1^\theta$. Let $\varepsilon$ decrease to zero. This gives \eqref{eq:interpA} and both coefficient estimates.

\pstep{Step 3: ultraproducts, subspaces and quotients}On simple inputs and finite output sets each analysis map is a finite scalar matrix. Its bound passes to ultraproducts by representing the finitely many input values and taking the ultralimit of both norms. It passes to subspaces by restriction and to quotients by lifting these values with factor $1+\varepsilon$. Density, exhaustion of Fourier frequencies and the witness argument in Proposition~\ref{prop:interpPack} now give \eqref{eq:distupper}. In particular the estimates pass to ultraproducts when the bounds are uniform. For packing itself one can also test a strict threshold below the given height on the representing inputs, then let that threshold increase to the original height.

\pstep{Step 4: the indices}Take infima and use Proposition~\ref{prop:typeobst}. For lattices with finite index $d$ from \eqref{eq:alllat}, Proposition~\ref{prop:lat} gives $D_{2/q}<\infty$ for every $q>d$. For infinite index \eqref{eq:twosided} forces $\theta_*^\loc=0$.
\end{proof}

\subsection{Two possible formulas}
For every superreflexive space the available bounds are
\[
 \max\{q_{\mc}(X),p_{\typ}(X)'\}
 \leq q_{\pack}(X)\leq 2/\theta_*^\loc(X).
\]
Is either inequality always an equality? In particular, is $q_{\pack}(X)=2/\theta_*^\loc(X)$? A positive answer to this second question would imply $\theta_*^\loc(X)>0$ for every superreflexive $X$ by Theorem~\ref{thm:packing}. This is a general subquotient problem, related to power decay of Pisier's modulus $\Delta_X$ by \cite[Corollaries 6.6--6.7 and Remark 7.2]{PisierHilb}. See also \cite[p.~16, preprint version]{delaSalle}. For lattices both equalities follow from Theorem~\ref{thm:latticeintro} and Proposition~\ref{prop:two}. Theorem~\ref{thm:kp} gives both for $Z_2$ without attainment of the packing infimum.

\subsection{A family beyond Banach lattices}
\begin{corollary}[Schatten classes and noncommutative $L^a$]\label{cor:nc}
Let $1<a<\infty$, let $\mathcal M$ be an infinite-dimensional von Neumann algebra, and let $X=L^a(\mathcal M)$ in the sense of Haagerup. Then
\[
 q_{\pack}(X)=q_W(X)=p_{\FT}(X)'=\max(a,a').
\]
All three analytic estimates hold at the indicated exponent. In particular this applies to the infinite-dimensional Schatten class $S_a$. For a fixed nonzero finite-dimensional algebra the indices are two.
\end{corollary}
\begin{proof}
First assume $\mathcal M$ is $\sigma$-finite. In Kosaki's compatible realization \cite{Kosaki}, interpolation between the algebra and its predual at $1/a$ gives $L^a(\mathcal M)$ isometrically. The midpoint is Hilbert. Reiteration gives the couples $(L^1,L^2)$ at $2/a'$ for $a<2$ and $(\mathcal M,L^2)$ at $2/a$ for $a>2$, in the compatible embeddings of this scale. Corollary~\ref{cor:interp} applies with uniform constants. At $a=2$ use the Hilbert estimates.

For general $\mathcal M$, each element has $\sigma$-finite left and right supports and belongs to the corresponding corner \cite[Remark 3.2]{HJX}. A countable set is contained in a common $\sigma$-finite corner by taking the join of these supports. Thus the same estimates hold on the essentially separable ranges of Bochner functions, since the corner inclusion is isometric.

An infinite-dimensional von Neumann algebra has arbitrarily large families of nonzero orthogonal projections. Otherwise a maximal finite family would decompose the identity into finitely many minimal projections and all matrix corners between them would have dimension at most one. Choose a normal state supported under each of $N$ such projections. The $a$th roots of their $L^1$ densities have norm one in $L^a$ and mutually orthogonal supports. For a linear combination the $a$th power of the absolute value is the sum of the densities weighted by the $a$th powers of the coefficient moduli. Thus the span is isometric to $\ell_N^a$. Proposition~\ref{prop:typeobst} gives all lower bounds. In finite dimension use equivalence with a Hilbert norm.
\end{proof}

\section{The logarithmic loss on the Kalton--Peck space}\label{sec:kp}
The gauge $\rho$ in Section~\ref{sec:consequences} defines $Z_2$ by completion of finite pairs in any equivalent Banach norm. All logarithms are natural unless a base is specified. For comparison we use the lattice
\begin{equation}\label{eq:comparison}
 Y=\Big(\bigoplus_{m\geq64}\ell^{a_m}_{2^m}\Big)_{\ell^2},
 \qquad
 \frac1{a_m}=\frac12-\gamma_m,\qquad
 \gamma_m=\frac{\log_2(1+m)}m .
\end{equation}

\begin{theorem}[Logarithmic loss for $Z_2$ and $Y$]\label{thm:kp}
For each of $X=Z_2$ and $X=Y$ the following estimates hold, with constants allowed to depend on the fixed norm of $X$.
\begin{align}
 \Pi_X(\lambda)&\asymp\lambda^{-2}\log^2(1/\lambda)
                    &&(\lambda\downarrow0),\label{eq:logcount}\\
 P_q(X)&\asymp W_q(X)\asymp F_q(X)\asymp (q-2)^{-1}
                    &&(q\downarrow2),\label{eq:logconstants}\\
 D_\theta^\loc(X)&\asymp D_\theta(X)\asymp D_\theta^{\UMD}(X)\asymp (1-\theta)^{-1}
                    &&(\theta\uparrow1).\label{eq:logdist}
\end{align}
Both spaces are UMD, $\mathcal P(X)=\mathcal W(X)=(2,\infty)$, and
\[
 \theta_*^\loc(X)=\theta_*(X)=1,\qquad q_{\pack}(X)=q_W(X)=q_{\mc}(X)=p_{\typ}(X)'=p_{\FT}(X)'=2.
\]
The space $Y$ is intermediate UMD. Conditional on the nonrepresentation theorem of \cite{SS}, $Z_2$ is not intermediate UMD.
\end{theorem}

The first jet, consisting of the value and derivative of an analytic function at an interpolation point, is classical. See Rochberg and Weiss \cite{RW} for analytic differentiation, Kalton \cite{KalDiff} for centralizers on K\"othe spaces, and Cabello S\'anchez, Castillo and Kalton \cite{CCK} for the Kalton--Peck space and higher derived spaces. Corr\^ea \cite{Correa} studies type, cotype and twisted sums from families. The subquotient formulation for each $\theta<1$ appears in \cite{SS}. We give the calculation to track the distortion for a fixed UMD endpoint. The estimates use no nonrepresentation theorem.

\subsection{Upper bounds for the distortion}
Fix $0<\theta<1$, set $\delta=(1-\theta)/2$ and use normalized arc measure on the unit circle. The analytic function
\[
 w(z)=\frac{2i}{\pi}\log\frac{1+z}{1-z}\qquad (|z|<1)
\]
uses the logarithm in the right half-plane. Its real part lies between $-1$ and $1$, with boundary values $\sigma=\pm1$ on the two open semicircles $E_\sigma$. We have $w(0)=0$ and $c=\delta w'(0)=4i\delta/\pi$. Put
\[
 \frac1{r_\sigma}=\frac{1-\sigma\delta}{2},
 \qquad V_\theta=\Big(\bigoplus_{\sigma=\pm1} L^2(E_\sigma;\ell^{r_\sigma})\Big)_{\ell^2}.
\]
By Bochner interpolation, $V_\theta=[B,H]_\theta$ isometrically. Here $H$ has both inner exponents two and $B$ has inner exponents $4$ on $E_+$ and $4/3$ on $E_-$. In particular the UMD space $B$ is fixed independently of $\theta$.

Let $\mathcal A_\theta$ be the closure in $V_\theta$ of boundary traces of analytic polynomials with finite coordinate support. For a finitely supported $x$ define
\[
 B_x(z)_j=x_j\left(\frac{\norm x_2}{|x_j|}\right)^{\delta w(z)}
\]
on the nonzero coordinates and put the other coordinates equal to zero. Then
\begin{equation}\label{eq:selector}
 B_x(0)=x,\qquad B_x'(0)=c\Omega(x),\qquad
 \norm{B_x(\zeta)}_{r_\sigma}=\norm x_2\quad(\zeta\in E_\sigma).
\end{equation}
The last equality uses $(1-\sigma\delta)r_\sigma=2$. These finite-coordinate functions are bounded analytic and belong to $\mathcal A_\theta$ by radial dilation, polynomial approximation and dominated convergence of their boundary values.

For a bounded analytic $F$ with finite coordinate support one has
\[
 \norm{F(0)}_2\leq\norm F_{V_\theta}.
\]
Indeed test $F(0)$ against a finitely supported unit vector $d$ in the bilinear pairing. Replace $d$ by the selector with exponent $-\delta w$ in place of $\delta w$. Its boundary norm in $\ell^{r_\sigma'}$ is one, and averaging the analytic scalar pairing gives the estimate by Cauchy--Schwarz. With $x=F(0)$ the function $(F-B_x)/z$ is bounded analytic after removing the singularity. Applying the same estimate gives
\[
 \norm{F'(0)-c\Omega(x)}_2\leq \norm F_{V_\theta}+\norm x_2.
\]
Consequently $J F=(F(0),F'(0)/c)$ extends to a bounded map $\mathcal A_\theta\to Z_2$ with norm at most $C/\delta$. On the bounded finite-coordinate functions used here its extension agrees with the formula by radial approximation.

Conversely, for a finite pair $(x,y)$ put $h=y-\Omega(x)$. The function
\[
 F(z)=B_x(z)+czB_h(z)
\]
satisfies $JF=(x,y)$ and $\norm F_{V_\theta}\leq\norm x_2+|c|\norm h_2\leq C\rho(x,y)$ uniformly in $\theta$. The induced inverse into $\mathcal A_\theta/\ker J$ is linear on finite pairs by uniqueness of the coset. Its uniform bound extends it to all of $Z_2$, and composition with the induced $J$ is the identity by density. This proves surjectivity and
\begin{equation}\label{eq:kpcost}
 D_\theta^{\UMD}(Z_2)\lesssim (1-\theta)^{-1}.
\end{equation}
It also proves UMD by permanence under closed subspaces and quotients.

For $Y$, put $\eta=1-\theta$ and choose
\[
 \frac1{s_m}=\frac12-\min(\gamma_m,\eta/4),
 \qquad
 \frac1{u_m}=\frac12-\min(\gamma_m/\eta,1/4).
\]
Then $2\leq u_m\leq4$ and the Hilbert sum of $\ell^{s_m}_{2^m}$ is the interpolant at $\theta$ of the corresponding sum with exponents $u_m$ and the Hilbert sum with exponents two. The first sum is UMD by the uniform martingale transform argument in Theorem~\ref{thm:spectra}. As $\gamma_m\leq1/8$ for $m\geq64$, at $\theta=1/2$ the interpolant equals $Y$ isometrically. At every $\theta$ the coordinate identity has distortion bounded by
\[
 \sup_{m\geq64}2^{m(\gamma_m-\eta/4)_+}
 =\sup_{m\geq64}\max\{1,(1+m)2^{-m\eta/4}\}\lesssim\eta^{-1}.
\]
Indeed one direction is contractive in every block and the last estimate follows by maximizing $t e^{-ct\eta}$. This proves the analogue of \eqref{eq:kpcost} for $Y$.

\subsection{The lower bounds on one spatial interval}
Let $N=2^m$, $m\geq64$, and take either the centered Fourier matrix of Lemma~\ref{lem:matrix} or the corresponding Walsh sign matrix. In both cases $UU^*=NI$. We claim that in each space there are $N$ vectors of norm at most one such that
\begin{equation}\label{eq:flatloss}
 \left\|\frac1N\sum_{j=1}^{N}U_{kj}v_j\right\|_X
 \gtrsim (1+m)N^{-1/2}\qquad\text{for every row }k.
\end{equation}
In $Z_2$ take $v_j=(e_j,0)$ up to a fixed normalizing factor. The output first coordinate $x$ before normalization has modulus $1/N$ in each entry. Hence $\Omega(x)=\frac12(\log N)x$ and
\[
 \rho(x,0)=N^{-1/2}(1+\tfrac12\log N).
\]
One can reverse the test by taking $v_j=(b_j,\Omega(b_j))$, $b_j=N^{-1/2}(\overline{U_{kj}})_{k=1}^N$. Now the averaged output is $(e_k,\frac12(\log N)e_k)/\sqrt N$ and has the same gauge. For $Y$ take $v_j=N^{-1/a_m}(\overline{U_{kj}})_{k=1}^N$ in block $m$. The output norm is $N^{-1/a_m}=(1+m)N^{-1/2}$, proving \eqref{eq:flatloss}.

Use the $v_j$ as values of a unit-bounded step function on $N$ consecutive equal intervals partitioning $[0,1)$. In the Fourier case each centered coefficient has the extra sinc factor from Lemma~\ref{lem:matrix}, bounded below by $2/\pi$. In the Walsh case \eqref{eq:flatloss} gives the coefficients directly. Lemma~\ref{lem:onetile} realizes all the Fourier coefficients on a common unit interval with a fixed positive factor independent of $N$. Consequently, for a fixed $c_1>0$ and $\lambda_m=c_1(1+m)2^{-m/2}$,
\begin{align}
 \Pi_X(\lambda_m)&\geq 2^m,\label{eq:kpsequence}\\
 \min\{P_q(X),W_q(X),F_q(X)\}
 &\gtrsim (1+m)2^{-m(1/2-1/q)} .\label{eq:kplower}
\end{align}

\begin{proof}[Completion of the proof of Theorem~\ref{thm:kp}]
The distortion upper bounds and \eqref{eq:distupper} give the three analytic upper bounds $O((q-2)^{-1})$ for $2<q\leq3$. In \eqref{eq:kplower} take $m$ comparable to $(q-2)^{-1}$ as $q\downarrow2$. This proves the matching lower bounds, and \eqref{eq:distupper} then forces $D_\theta^\loc(X)\gtrsim(1-\theta)^{-1}$ for $\theta$ close to one. At $q=2$ the lower bound grows unboundedly with $m$. The upper bounds at every $q>2$ and Proposition~\ref{prop:typeobst} give the claimed spectra and indices.

For small $\lambda$, set $t=\log(1/\lambda)$ and $q=2+1/t$. Then
\[
 \Pi_X(\lambda)\leq (P_q(X)/\lambda)^q
 \lesssim \lambda^{-2}t^2,
\]
since $\lambda^{-1/t}=e$ and $t^{1/t}$ stays bounded. Conversely choose the largest $m\geq64$ with $\lambda_m\geq\lambda$. The successive heights have ratios bounded above and below by positive constants, so $\lambda_m\asymp\lambda$ and $m\asymp t$. By monotonicity and \eqref{eq:kpsequence},
\[
 \Pi_X(\lambda)\geq 2^m=c_1^2(1+m)^2/\lambda_m^2
 \gtrsim \lambda^{-2}t^2 .
\]
This proves the last quantitative assertion. Only the conditional representation distinction invokes the main theorem of \cite{SS}.
\end{proof}

\subsection{The finite sections}
Write $Z_2^{[n]}$ for the subspace of pairs supported on the first $n$ coordinates in each channel, with the inherited norm.

\begin{corollary}[Finite sections of $Z_2$]\label{cor:finite}
Uniformly in $n\geq1$ and sufficiently small $\lambda>0$,
\begin{equation}\label{eq:finite}
 \Pi_{Z_2^{[n]}}(\lambda)\asymp
 \lambda^{-2}\big(1+\min\{\log n,\log(1/\lambda)\}\big)^2.
\end{equation}
For $2\leq q\leq3$, each of $P_q,W_q,F_q$ on this section is comparable to
\[
 1+\min\{\log n,(q-2)^{-1}\},
\]
with $(q-2)^{-1}=\infty$ at two.
\end{corollary}
Thus the one-interval test also describes the transition between dimension and height.
\begin{proof}
Let $A=1+\log n$. Then $\norm{\Omega(x)}_2\lesssim A\norm x_2$. Indeed, for a unit vector the weights $p_j=|x_j|^2$ satisfy
$\sum_{j:\log(1/p_j)>t}p_j\leq\min(1,ne^{-t})$, omitting zero entries. Integration against $2t\,dt$ proves the claim. Hence the Hilbert norm
$h(x,y)=(A^2\norm x_2^2+\norm y_2^2)^{1/2}$ satisfies
$\rho\lesssim h\lesssim A\rho$.
The Hilbert estimates give $P_q,W_q,F_q\lesssim A$, uniformly in the stated range, and $\Pi(\lambda)\lesssim A^2\lambda^{-2}$. Combine these with restriction from $Z_2$ for both upper bounds.

For the lower bounds take $M=2^m$, set $k=\min(m,\lfloor\log_2 n\rfloor)$, $K=2^k$, and $L=M/K$. In the $M$ consecutive steps use
\[
 v_{i+Kj}=(z_j e_{i+1},0),\quad 0\leq i<K,\quad 0\leq j<L,
 \qquad z_j=\exp(\pi i j^2/L).
\]
For even $L$ this chirp is periodic modulo $L$, with zero cyclic autocorrelation at every nonzero shift by geometric summation. Its unnormalized Fourier transform therefore has constant modulus $\sqrt L$. This also holds for $L=1$. At each centered frequency the discrete average has $K$ first-channel coordinates of modulus $\sqrt L/M$ and zero second channel. Its gauge is
\[
 M^{-1/2}(1+\tfrac12\log K).
\]
The continuous coefficient differs by the same sinc factor as before. Thus a fixed normalization gives at least $2^m$ heavy tiles at height $c(1+k)2^{-m/2}$. For $m\geq4$ these heights decrease with consecutive ratios uniformly bounded away from zero and one. The largest admissible $m$ satisfies $m\asymp\log(1/\lambda)$ uniformly in $n$, proving \eqref{eq:finite}.

For the three norm lower bounds use the original test \eqref{eq:flatloss} for $Z_2$ at any $2^m\leq n$. Its computation works also for $0\leq m<64$. Take $m=\lfloor\min(\log_2 n,(q-2)^{-1})\rfloor$. Then $2^{-m(1/2-1/q)}$ is bounded below by an absolute constant, proving the claim.
\end{proof}

The estimates of Theorem~\ref{thm:kp} compare orders up to multiplicative constants. Conditional on the nonrepresentation theorem of \cite{SS}, even these orders together with the two sets of admissible packet exponents do not characterize intermediate UMD within the UMD class. The subquotient construction also transfers to $Z_2$ every isomorphic property of intermediate UMD spaces inherited by both closed subspaces and quotients. No nonrepresentation assertion is used in either of our two main theorems.

\Needspace{8\baselineskip}
\section*{Use of artificial intelligence}
We used Gemini Carbon to help us quickly locate and read the recent preprints by Di Plinio~\cite{DP} and by Chang, Jiao, Os\k{e}kowski and Wu~\cite{CJOW}, and to verify the statements and hypotheses cited here against the original texts. Most of the arguments here are combination of the well known facts and just synchronization of these ideas by the Authors. Gemini also helped us to develop and check some mathematical arguments and run numerical tests.

\bigskip
\begingroup\small\setlength{\parskip}{6pt}\raggedright
\noindent\textsc{Veli Shakhmurov}, Department of Industrial Engineering, Antalya Bilim University, Antalya~07190,~Turkey.\\
\textit{Email address:} \href{mailto:veli.sahmurov@antalya.edu.tr}{\texttt{veli.sahmurov@antalya.edu.tr}}

\noindent\textsc{Rishad Shahmurov} (corresponding author), Cellular Products Research and Development, 595 East Crossville Road, Roswell, GA 30075, USA.\\
\textit{Email address:} \href{mailto:rshahmurov@crimson.ua.edu}{\texttt{rshahmurov@crimson.ua.edu}}
\endgroup
\end{document}